\documentclass[11pt,a4paper]{article}
\usepackage[T1]{fontenc}
\usepackage{lmodern,amsmath,amssymb,amsthm,mathtools}
\usepackage[margin=28mm]{geometry}
\usepackage{microtype}
\usepackage{hyperref}
\hypersetup{colorlinks=true,linkcolor=black,citecolor=blue,urlcolor=blue,
 pdftitle={Harmonic Traceless Ricci Flow on Closed Three-Dimensional Manifolds},
 pdfauthor={Sergey E. Stepanov and Irina I. Tsyganok},
 pdfkeywords={Chen--Nagano variations, Ricci flow, geometric analysis, stability}}
\numberwithin{equation}{section}
\newtheorem{theorem}{Theorem}[section]
\newtheorem{mainthm}{Theorem}

\newtheorem{proposition}[theorem]{Proposition}
\newtheorem{lemma}[theorem]{Lemma}
\newtheorem{corollary}[theorem]{Corollary}
\theoremstyle{definition}
\newtheorem{definition}[theorem]{Definition}
\theoremstyle{remark}
\newtheorem{remark}[theorem]{Remark}
\newcommand{\Ric}{\operatorname{Ric}}
\newcommand{\Riem}{\mathring{R}}
\newcommand{\tr}{\operatorname{tr}}
\newcommand{\Vol}{\operatorname{Vol}}
\newcommand{\divg}{\operatorname{div}}
\newcommand{\Lie}{\mathcal L}
\newcommand{\ddv}{\,dv_g}

\newcommand{\ip}[2]{\langle #1,#2\rangle}
\newcommand{\T}{\mathcal T}
\newcommand{\TT}{\operatorname{TT}}
\newcommand{\im}{\operatorname{Im}}
\newcommand{\Id}{\operatorname{Id}}

\title{Harmonic Traceless Ricci Flow on Closed Three-Dimensional Manifolds: Local Well-Posedness and Dynamical Stability}
\author{Sergey E. Stepanov \and Irina I. Tsyganok}
\date{}
\begin{document}
\maketitle
\begin{abstract}
The aim of this paper is to construct a volume-preserving second-order geometric flow governed by the Chen--Nagano harmonic variation constraint and to establish its analytical and dynamical properties. We introduce the harmonic traceless Ricci flow $\partial_tg=-2P_g(\Ric_g^0)$. Its stationary metrics are precisely the Einstein metrics, and its velocity coincides with the volume-normalized Ricci velocity if and only if scalar curvature is constant (Theorem A). In dimension three we establish exact variational and curvature evolution identities, normal ellipticity after DeTurck gauging, and short-time well-posedness in the absence of Killing fields and in specified invariant classes. A cancellation identity at space forms yields a uniform quadratic $L^2$ remainder on a divergence-free slice even when the Killing kernel changes dimension. The space-form spectrum yields nonlinear stability of closed hyperbolic metrics and normal stability of spherical and flat metrics under explicit symmetry hypotheses. A moving DeTurck gauge establishes stability of a regularized equation near the round sphere without symmetry restrictions. An integral pinching criterion ensures existence of a spherical equilibrium, while the original flow on Berger spheres converges exponentially to the round metric for all positive initial parameters, even though its traceless Ricci energy need not decrease.
\end{abstract}
\clearpage\tableofcontents

\section{Introduction and variational motivation}
Throughout, a closed manifold is smooth, compact, connected and without boundary. The variational theory of the Einstein--Hilbert functional
\begin{equation}\label{EH}
 S(g)=\int_M s_g\ddv
\end{equation}
provides a natural approach to Einstein metrics \cite{Besse,BE,Koiso}. The harmonic metric theory of Chen and Nagano \cite{CN,Chen} singles out a differential constraint on infinitesimal metric variations. In our conventions, for a symmetric covariant $2$-tensor $h$ and a $1$-form $\theta$, set
\begin{equation}\label{Bdef}
 (\delta_g h)_i=-\nabla^j h_{ji},\qquad
 \delta_g\theta=-\nabla^i\theta_i,\qquad
 B_gh=\delta_gh+\tfrac12 d\tr_gh.
\end{equation}
The formal adjoint is
\begin{equation}\label{Bstar}
 B_g^*\theta=\delta_g^*\theta+\tfrac12(\delta_g\theta)g,
 \qquad \delta_g^*\theta=\tfrac12\Lie_{\theta^\sharp}g.
\end{equation}
The space of admissible volume-preserving harmonic directions is
\begin{equation}\label{V}
 V_g=\{h:B_gh=0,\ \ip{h}{g}_{L^2(g)}=0\}.
\end{equation}
Here and below the same notation denotes its closed $L^2$ realization when a projection is taken. In particular, the equation $B_gh=0$ is interpreted distributionally in that realization. The infinitesimal volume constraint in \eqref{V} follows from $D\Vol_g(h)=\tfrac12\int_M\tr_gh\ddv$. Let $P_g$ be the orthogonal projection onto $V_g$.

The contracted Bianchi identity implies $B_g\Ric_g=0$ and $B_gg=0$. Consequently the velocity of the volume-normalized Ricci flow is an admissible harmonic direction. The Einstein--Hilbert differential restricted to $V_g$ is
\begin{equation}\label{varS}
 DS_g(h)=-\int_M\ip{\Ric_g-\tfrac12s_gg}{h}_g\ddv,\qquad h\in V_g.
\end{equation}
Our preceding work on the harmonic variational principle relates its critical metrics to Ricci solitons \cite{HVP}; in dimension three the classification of Ivey \cite{Ivey} gives constant sectional curvature. Here we construct an evolution equation using the same harmonic constraint but with a different driving tensor. In dimension $n\geq3$, write
\[
 \Ric_g^0=\Ric_g-\tfrac{s_g}{n}g,\qquad
 \bar s_g=\Vol_g^{-1}\int_Ms_g\ddv.
\]
\begin{definition}\label{flowdef}
 The \emph{harmonic traceless Ricci flow} is the geometric evolution equation
 \begin{equation}\label{HTRF}
 \partial_t g=-2P_g(\Ric_g^0)=-2\T(g).
 \end{equation}
\end{definition}
The orthogonal projection enforces the harmonic gauge and the integral volume constraint. It is not assumed that the distribution $g\mapsto V_g$ is integrable. In particular, \eqref{HTRF} is not identified with a gradient flow on a putative submanifold of harmonic metrics.

\subsection{Comparison with the Hamilton--Perelman Ricci flow}\label{subsec:comparison}
The Hamilton--Perelman approach to geometric evolution and the harmonic traceless Ricci flow developed here are based on two distinct analytical and variational principles. The former evolves a metric by a local curvature operator and exploits the resulting reaction--diffusion equations; the latter is a second-order nonlocal projection evolution subject to the differential and integral constraints of Chen--Nagano theory. The difference is not merely the replacement of the Ricci tensor by its traceless part: the projection $P_g$ is an essential constituent of the equation. We make this distinction precise in five respects.

\paragraph{1. Local versus nonlocal evolution.}
Hamilton's Ricci flow \cite{Hamilton} and its volume-normalized counterpart in dimension three are, respectively,
\[
 \partial_tg=-2\Ric_g,\qquad
 \partial_tg=-2\Ric_g+\tfrac23\bar s_g g.
\]
The unnormalized equation is a local second-order differential equation, while the normalization adds a spatially constant coefficient determined by the total scalar curvature. In contrast, the harmonic traceless Ricci flow has the elliptic representation
\[
 \partial_tg=-2\Ric_g^0+2B_g^*\theta_g,
 \qquad B_gB_g^*\theta_g=-\tfrac16 ds_g.
\]
The correction is a tensor field obtained by solving an elliptic problem on the entire manifold, with the solution taken modulo the Killing kernel. Even the second-order part of the linearized evolution is consequently nonlocal. In a neighborhood where the elliptic constraint can be inverted smoothly, this representation yields a pseudodifferential principal symbol of order two (Section~\ref{sec:local}); the coupled formulation is parabolic--elliptic after a DeTurck modification. The projection is intrinsic to the evolution, whereas the DeTurck vector field in the analytical existence proof is an auxiliary diffeomorphism gauge. These two roles must be distinguished.

The relation between the two geometric velocities is nevertheless exact: Theorem~\ref{different} shows that they agree at a given metric if and only if $ds_g=0$. The equivalent geometric criterion in terms of the elliptic potential is stated in Theorem~\ref{main:A}; its integral proof is given in Section~\ref{subsec:coincidence}. This identifies precisely the common regime of the two flows. In particular, locally homogeneous normalized Ricci trajectories are trajectories of the harmonic traceless Ricci flow (Corollary~\ref{homogeneous-coincidence}); the Berger solutions in Section~\ref{subsec:berger} provide a global realization of this regime.

\paragraph{2. Variational structure and intrinsic volume preservation.}
The classical Ricci velocity is not the ordinary $L^2$ gradient of the Einstein--Hilbert functional on the space of Riemannian metrics. Perelman's functionals $\mathcal F$ and $\mathcal W$, involving an additional scalar field and, for $\mathcal W$, a scale parameter, provide a different variational and entropy framework \cite{Perelman}. The unnormalized Ricci flow satisfies $d\Vol_g/dt=-\int_Ms_g\,dv_g$, and a round positively curved metric shrinks homothetically to zero size in finite time. The standard normalized Ricci flow restores volume preservation by a global scalar normalization.

Our evolution is constructed instead by projecting the traceless Ricci driving tensor onto the admissible distribution $V_g$. Its two constraints hold identically along a smooth solution:
\[
 B_g(\partial_tg)=0,\qquad
 \frac{d}{dt}\Vol_g=\tfrac12\int_M\tr_g(\partial_tg)\,dv_g=0.
\]
No auxiliary evolving scalar field or subsequent volume rescaling is required. There is also a precise relation to the normalized Ricci direction: if $H_g=\Ric_g-(\bar s_g/3)g$, then $H_g\in V_g$ and
\[
 \T(g)=(J_g^{\rm tf})^*J_g^{\rm tf}H_g,
 \qquad J_g^{\rm tf}:V_g\longrightarrow L^2(S_0^2T^*M),\quad
 J_g^{\rm tf}h=h^0.
\]
Thus the flow is a positive, self-adjoint preconditioning of the normalized Ricci direction on the space of harmonic variations. The preconditioning operator is coercive for a fixed smooth metric, as shown in Section~\ref{sec:proj}. This gives a concrete variational-projection interpretation, without requiring the distribution $V_g$ to be integrable or identifying the velocity with the $L^2$ gradient of the curvature-square functional. In particular, the Einstein--Hilbert evolution identity \eqref{Sprime} distinguishes the present construction from an unconstrained gradient ascent of $S$.

\paragraph{3. Conformal and diffeomorphism directions.}
Both geometric flows are diffeomorphism equivariant. The ordinary Ricci--DeTurck operator has principal symbol $- |\xi|^2\Id$ on symmetric $2$-tensors; the volume normalization does not change this symbol. The new flow has a different principal structure. Its harmonic projection has symbol $\pi_\xi$, the orthogonal projection onto
\[
 \{h:h(\xi^\sharp,\cdot)=\tfrac12\tr_gh\,\xi\}.
\]
The projection retains a scalar sector as well as a transverse-traceless sector; harmonic variations are not simply TT-tensors. After the DeTurck modification the full symbol in dimension three has the eigenvalues
\[
 -|\xi|^2\quad\text{(multiplicity five)},\qquad
 -\tfrac19|\xi|^2\quad\text{(multiplicity one)}.
\]
The second eigenvalue corresponds to a mixed scalar-potential mode rather than to an arbitrary pure trace tensor. It gives a quantitative measure of the different diffusion induced by the harmonic constraint (Theorem~\ref{symbolthm}). In particular, normal ellipticity does not require the principal symbol to be negative definite as a quadratic form in the standard tensor inner product. On the round sphere the first spherical harmonics require a separate finite-dimensional gauge treatment, which we give in Section~\ref{subsec:moving}. The distinction lies in the principal diffusion and the treatment of the exceptional gauge modes.

\paragraph{4. Integral curvature control in place of a local maximum-principle argument.}
The classical scalar curvature equation $\partial_ts_g=\Delta s_g+2|\Ric_g|^2$ and the tensor reaction--diffusion equations are fundamental to Hamilton's maximum-principle and curvature-pinching methods \cite{Hamilton}. For the harmonic projected equation the elliptic correction contributes derivatives of a globally determined potential; the ordinary pointwise maximum-principle arguments for Ricci flow therefore do not directly carry over. Our approach uses the exact integral identities for
\[
 \mathcal E(g)=\int_M|\Ric_g^0|^2\,dv_g,\qquad
 \mathcal F(g)=\int_M(s_g-\bar s_g)^2\,dv_g,
\]
where $\mathcal F(g)$ here denotes the scalar curvature variance, not Perelman's functional. In particular, Corollary~\ref{combined} identifies the leading dissipative terms of the evolution of $\mathcal E+\tfrac12\mathcal F$:
\[
 -2\int_M|\nabla\Ric_g^0|^2\,dv_g
 -\tfrac1{27}\int_M|ds_g|^2\,dv_g.
\]
This separates the principal dissipation from the curvature and elliptic remainder terms. Proposition~\ref{almost} also gives a two-sided estimate for the velocity in terms of the $L^2$-norm of $\Ric_g^0$ under nonnegative Ricci curvature, independently of the dimension of the Killing kernel. The stability theory below combines these variational and integral structures with elliptic regularity and the spectrum of the gauged operator. Neither automatic preservation of positive curvature nor unconditional monotonicity of the combined curvature functional is needed for the stability theorems.

\paragraph{5. Stationary metrics and the geometric objective.}
The Ricci flow and its surgery theory provide the analytical foundation of three-dimensional geometrization \cite{PerelmanSurgery}. Its self-similar solutions are Ricci solitons, and Ivey's theorem \cite{Ivey} identifies compact three-dimensional Ricci solitons with constant-curvature metrics. Strictly speaking, the stationary metrics of the unnormalized Ricci flow are Ricci-flat, while those of the volume-normalized equation are Einstein. For the present flow the equilibrium characterization follows directly from the projection: the identity
\[
 \ip{P_g(\Ric_g^0)}{H_g}_{L^2(g)}
 =\int_M|\Ric_g^0|^2\,dv_g
\]
shows that $\T(g)=0$ if and only if $\Ric_g^0=0$ (Theorem~\ref{stationary}). In dimension three this is precisely constant sectional curvature. Unlike the preceding harmonic critical-point characterization, this proof does not require the classification of solitons. The geometric objective here is to realize these distinguished metrics dynamically through a volume-preserving harmonic constraint, to establish the corresponding stability basins, and to develop integral curvature estimates for further convergence criteria. The results are complementary to the Hamilton--Perelman program, and the stability conclusions proved below concern evolution near space forms rather than a surgery or geometrization procedure.

\subsection{Other variational evolutions and the results of this paper}
Two further comparisons explain the choice of the driving tensor. The unprojected equation $\partial_tg=-2\Ric_g^0$ is the Ricci--Bourguignon equation with parameter $1/n$, above the usual strictly parabolic range \cite{RB}. The harmonic projection of the Einstein tensor, which gives the restricted ascending gradient direction of \eqref{EH}, also has a scalar mode of the wrong principal sign when $n>2$. Indeed, on the symbol kernel of $B_g$ the symbol of the Ricci variation is $\tfrac12|\xi|^2h$. For $k_\xi=g+(n-2)\xi\otimes\xi/|\xi|^2$ one has $\tr_g k_\xi=2(n-1)$ and $\pi_\xi g=2k_\xi/n$. Thus the linearized ascending direction $-P_g(\Ric_g-\tfrac12s_gg)$ has positive scalar principal eigenvalue $(n-2)|\xi|^2/(2n)$ on $k_\xi$. By contrast, the projected traceless driving tensor in \eqref{HTRF} yields a dissipative scalar principal mode.

The fourth-order conformal evolution studied by Chang \cite{Chang} and the integral pinching and conformal deformation results of Catino and Djadli \cite{CatinoDjadli} are particularly relevant to the integral-geometric motivation of our construction. Chang's equation evolves in a fixed conformal class and gives small-energy global existence and convergence under the respective hypotheses of that work. Catino and Djadli obtain a conformal metric of positive Ricci curvature under an integral curvature pinching condition. These methods illustrate the strength of curvature-square integrals in dimension three. The present flow develops this variational and integral perspective at second order, allowing both conformal and transverse-traceless perturbations and imposing the harmonic constraint through an elliptic equation for a $1$-form. Its convergence theorems follow from the elliptic and parabolic analysis developed here; they are not consequences of the convergence of a different flow.

The paper proceeds from the variational and integral identities (Section~\ref{sec:proj}) to normal ellipticity, local well-posedness and the rank-changing projection (Section~\ref{sec:local}), then to the full space-form spectrum and stability theory (Section~\ref{sec:stability}), and finally to integral pinching and global homogeneous dynamics (Section~\ref{sec:pinching}). The analysis of the complementary tensor sectors uses the Lichnerowicz commutators and decompositions discussed by Delay \cite{Delay}.

\paragraph{Conventions.} Except where explicitly stated otherwise, $n=3$. The rough Laplacian is $\Delta=\nabla^i\nabla_i$ (nonpositive), whereas the Hodge Laplacian is $\Delta_H=d\delta+\delta d$ (nonnegative). The curvature action on symmetric tensors is $(\Riem_g h)_{ij}=R_{ikjl}h^{kl}$, so for a space form of curvature $\kappa$ one has $\Riem_g h=\kappa((\tr_gh)g-h)$. The Lichnerowicz Laplacian with nonnegative principal part is
\[
 \Delta_Lh=-\Delta h+\Ric_g\circ h+h\circ\Ric_g-2\Riem_gh.
\]
The notation $\divg_gX=\nabla_iX^i$ is reserved for the positive divergence of a vector field. A superscript $0$ denotes the traceless part. Sobolev norms for a variable metric near a fixed smooth metric are taken using that fixed background unless otherwise indicated.

\newpage
\subsection{Purpose and main theorem}\label{subsec:main-theorems}
The principal aim of this paper is to construct a volume-preserving second-order geometric evolution that intrinsically realizes the Chen--Nagano variational constraint and to develop the analytical and dynamical theory of its equilibria. The following theorem identifies the geometric content of the equation and its precise relation to the volume-normalized Ricci flow.

\begin{mainthm}[Stationary metrics and coincidence of the flows]\label{main:A}
 Let $(M^n,g)$ be a closed connected Riemannian manifold, $n\geq3$. Every smooth solution of \eqref{HTRF} preserves volume and satisfies $B_g(\partial_tg)=0$. A metric is stationary for \eqref{HTRF} if and only if it is Einstein; in dimension three this is equivalent to constant sectional curvature.

 The equality of the harmonic traceless Ricci velocity and the volume-normalized Ricci velocity,
 \[
 -2P_g(\Ric_g^0)=-2\Ric_g+\frac{2\bar s_g}{n}g,
 \]
 holds if and only if $s_g$ is constant on $M$.
 If $\theta_g$ solves the elliptic equation
 \[
 B_gB_g^*\theta_g=-\frac{n-2}{2n}ds_g,
 \qquad X_g=\theta_g^\sharp,
 \]
 then an equivalent geometric criterion is $\Lie_{X_g}s_g\geq0$ on $M$. In particular, the two equations coincide along every trajectory of locally homogeneous metrics.
\end{mainthm}
\noindent\emph{Proofs:} Proposition~\ref{explicit}, Theorems~\ref{stationary} and~\ref{different}, and Corollary~\ref{homogeneous-coincidence}.

The subsequent analysis establishes exact identities relating the restricted Einstein--Hilbert differential, the projected velocity and curvature integrals. We prove normal ellipticity after DeTurck gauging and short-time existence and uniqueness in the regular elliptic regimes. At a space form we identify a cancellation mechanism that controls the projection in $L^2$ despite changes in the dimension of the Killing kernel. The spectral analysis leads to nonlinear stability of closed hyperbolic metrics and normal stability of spherical and flat metrics in the specified invariant classes; a moving background gives a stability theorem for a regularized equation near the round sphere. Finally, integral pinching yields a quantitative criterion for existence of spherical equilibria, and the Berger family provides a global convergence theorem for actual solutions of the original equation. These results connect the variational characterization of the equilibria with the analytical structure and dynamics of the new flow.

\section{Harmonic projection and curvature evolution}\label{sec:proj}
\subsection{Orthogonal decomposition and stationary metrics}
Set $A_g=B_gB_g^*$ on $1$-forms. With $C_gh=h-\tfrac12(\tr_gh)g$ the trace-reversal operator, one has
\begin{equation}\label{traceRev}
 B_g=\delta_g C_g,\qquad B_g^*=C_g\delta_g^*.
\end{equation}
For $n\geq3$, $C_g$ is a self-adjoint pointwise isomorphism: on pure trace tensors it is multiplication by $1-n/2$. We use the notation
\[ (\delta_g^*\theta)^0=\delta_g^*\theta+\tfrac1n(\delta_g\theta)g. \]
It follows that
\begin{align}\label{Aform}
 A_g&=\delta_g(\delta_g^*\cdot)^0+\frac{(n-2)^2}{4n}d\delta_g\\
 &=\tfrac12(\nabla^*\nabla-\Ric_g)+\tfrac{n-2}{4}d\delta_g.\notag
\end{align}
Here the Ricci tensor acts as an endomorphism of $1$-forms. Indeed, the first identity follows by orthogonality of the trace and traceless components of $B_g^*\theta$. The second follows from the commutation of covariant derivatives in $\delta_g\delta_g^*\theta$.

\begin{lemma}\label{kerlemma}
 The operator $A_g$ is elliptic, nonnegative and formally self-adjoint. For $n\geq3$,
 \begin{equation}\label{Kern}
 \ker A_g=\ker B_g^*=\{K^\flat: \Lie_Kg=0\}.
 \end{equation}
 In particular, on a round $3$-sphere its kernel has dimension six.
\end{lemma}
\begin{proof}
 For $\xi\ne0$, its principal symbol is
 \[
 \sigma_\xi(A_g)\theta=\tfrac12|\xi|^2\theta+\tfrac{n-2}{4}\ip{\xi}{\theta}\xi,
 \]
 which is positive definite. The identity $\ip{A_g\theta}{\theta}_{L^2}=\|B_g^*\theta\|_{L^2}^2$ proves the first equality of kernels. Equation \eqref{traceRev} and invertibility of $C_g$ prove the second. Equivalently, taking the trace in $B_g^*K^\flat=\tfrac12\Lie_Kg-\tfrac12(\divg_gK)g$ shows $\divg_gK=0$ and then $\Lie_Kg=0$.
\end{proof}

Let $A_g^\dagger$ denote the inverse on $(\ker A_g)^\perp$ and zero on $\ker A_g$. By elliptic regularity it is a pseudodifferential operator of order $-2$ at each fixed smooth metric. The orthogonal splitting is
\begin{equation}\label{split}
 L^2(S^2T^*M)=\im B_g^*\oplus_{L^2}\mathbb Rg\oplus_{L^2}V_g,
\end{equation}
where the image in $L^2$ is the closed image of $H^1$ $1$-forms. To see closedness, use the elliptic estimate for $B_g^*$ on the orthogonal complement of its finite-dimensional kernel. Also, $B_gg=0$, so $g$ is orthogonal to the image. For smooth $h$, \eqref{split} gives
\begin{equation}\label{Proj}
 P_gh=h-B_g^*A_g^\dagger B_gh-\frac{\int_M\tr_gh\ddv}{n\Vol_g}g.
\end{equation}
Thus $P_g$ is a classical pseudodifferential operator of order zero for fixed $g$. Surjectivity of the principal symbol of $B_g$ does not imply surjectivity of $B_g$ itself; its image is the orthogonal complement of \eqref{Kern}. This distinction will matter when the metric varies.

\begin{proposition}\label{explicit}
 For $n\geq3$, put $\theta_g=A_g^\dagger B_g(\Ric_g^0)$ and $X_g=\theta_g^\sharp$. Then
 \begin{equation}\label{elliptic}
 A_g\theta_g=-\frac{n-2}{2n}ds_g,\qquad
 \T(g)=\Ric_g^0-B_g^*\theta_g.
 \end{equation}
 The equation for $\theta_g$ is solvable for every smooth metric. Its solutions differ by Killing $1$-forms, and the tensor $B_g^*\theta_g$ is independent of the choice of solution. The flow is equivalently
 \begin{equation}\label{RFform}
 \partial_tg=-2\Ric_g+\Big(\frac2n s_g-\divg_gX_g\Big)g+\Lie_{X_g}g.
 \end{equation}
\end{proposition}
\begin{proof}
 Since $\delta_g\Ric_g=-\tfrac12ds_g$, one has $B_g\Ric_g^0=-\tfrac{n-2}{2n}ds_g$. The right-hand side is in $\im B_g$, hence is orthogonal to $\ker A_g$. Equation \eqref{Proj} and $\tr_g\Ric_g^0=0$ give \eqref{elliptic}. Substitution of \eqref{Bstar} gives \eqref{RFform}.
\end{proof}

\begin{theorem}\label{stationary}
 Every smooth solution of \eqref{HTRF} satisfies $\Vol_{g(t)}=\Vol_{g(0)}$ and $B_{g(t)}(\partial_tg)=0$. A smooth metric is stationary for \eqref{HTRF} if and only if it is Einstein. In dimension three this is equivalent to constant sectional curvature.
\end{theorem}
\begin{proof}
 The first assertions follow from $\T(g)\in V_g$. To characterize stationarity, note that
 \begin{equation}\label{test}
 H_g=\Ric_g-\frac{\bar s_g}{n}g\in V_g,
 \qquad H_g^0=\Ric_g^0.
 \end{equation}
 Thus
 \begin{equation}\label{testpair}
 \ip{\T(g)}{H_g}_{L^2(g)}=\ip{\Ric_g^0}{H_g}_{L^2(g)}=\int_M|\Ric_g^0|^2\ddv.
 \end{equation}
 If $\T(g)=0$, then $\Ric_g^0=0$; the converse is immediate. Schur's lemma and the curvature decomposition in dimension three complete the proof.
\end{proof}

There is an alternative description of the flow as a positive preconditioning of the normalized Ricci direction. On $V_g$ let $J_g^{\rm tf}h=h^0$, viewed as a bounded map into $L^2(S^2_0T^*M)$. Its adjoint is $P_g$ on the target space. Consequently $\T(g)=(J_g^{\rm tf})^*J_g^{\rm tf}H_g$. The operator $(J_g^{\rm tf})^*J_g^{\rm tf}$ is positive, self-adjoint and injective on $V_g$: a pure trace element of $V_g$ must be a constant multiple of $g$, and the volume constraint makes that constant zero. In fact it is coercive for a fixed smooth metric. To verify this directly, $B_gh=0$ implies $\delta_gh^0=-\frac{n-2}{2n}d\tr_gh$; the mean-zero Poincar\'e estimate $\|u\|_{L^2}\le C\|du\|_{H^{-1}}$ yields $\|h\|_{L^2}\le C\|h^0\|_{L^2}$. This description does not imply monotonicity of $S$.

\subsection{Coincidence with the volume-normalized Ricci flow}\label{subsec:coincidence}
The preconditioning interpretation above relates the two velocities at every metric. The following theorem characterizes precisely the metrics at which no change in the normalized Ricci velocity occurs. It also gives a geometric criterion for the vanishing of the nonlocal elliptic correction, in terms of the derivative of scalar curvature along its own elliptic potential.

\begin{theorem}[Coincidence criterion]\label{different}
 Let $(M^n,g)$ be a closed connected Riemannian manifold, $n\geq3$, and let $\theta_g$ be any solution of \eqref{elliptic}, with $X_g=\theta_g^\sharp$. Then
 \begin{equation}\label{lie-s-identity}
 \int_M\Lie_{X_g}s_g\ddv
 =-\frac{2n}{n-2}\|B_g^*\theta_g\|_{L^2(g)}^2\leq0.
 \end{equation}
 The harmonic traceless Ricci velocity equals the volume-normalized Ricci velocity, that is,
 \begin{equation}\label{coincidence-velocity}
 -2P_g(\Ric_g^0)=-2\Ric_g+\frac{2\bar s_g}{n}g,
 \end{equation}
 if and only if $s_g$ is constant on $M$. Equivalent criteria are $\Lie_{X_g}s_g\geq0$ everywhere on $M$, $B_g^*\theta_g=0$, and $P_g(\Ric_g^0)=\Ric_g^0$.
 In dimension three the coefficient in \eqref{lie-s-identity} is $-6$. If $s_g$ is nonconstant, the integral in \eqref{lie-s-identity} is strictly negative.
\end{theorem}
\begin{proof}
 Taking the $L^2(g)$ inner product of the elliptic equation in \eqref{elliptic} with $\theta_g$, we obtain
 \[
 \|B_g^*\theta_g\|_{L^2(g)}^2
 =-\frac{n-2}{2n}\int_M\ip{ds_g}{\theta_g}_g\ddv
 =-\frac{n-2}{2n}\int_M\Lie_{X_g}s_g\ddv.
 \]
 This proves \eqref{lie-s-identity}. If $\Lie_{X_g}s_g\geq0$ everywhere, the identity forces $B_g^*\theta_g=0$, and \eqref{elliptic} then gives $ds_g=0$. Conversely, if $s_g$ is constant, its Lie derivative vanishes and the elliptic equation is homogeneous, so Lemma~\ref{kerlemma} yields $B_g^*\theta_g=0$. The representation \eqref{elliptic} shows that the latter condition is equivalent to $P_g(\Ric_g^0)=\Ric_g^0$. When $s_g$ is constant, $s_g=\bar s_g$ and $H_g=\Ric_g^0$, which gives \eqref{coincidence-velocity}.

 Conversely, \eqref{coincidence-velocity} means $\T(g)=H_g$. Using \eqref{testpair} and the pointwise orthogonal decomposition $H_g=\Ric_g^0+(s_g-\bar s_g)g/n$, we find
 \[
 \begin{aligned}
 \|H_g\|_{L^2(g)}^2
 &=\ip{\T(g)}{H_g}_{L^2(g)}=\int_M|\Ric_g^0|^2\ddv,\\
 \|H_g\|_{L^2(g)}^2
 &=\int_M|\Ric_g^0|^2\ddv
 +\frac1n\int_M(s_g-\bar s_g)^2\ddv.
 \end{aligned}
 \]
 Thus $s_g=\bar s_g$. The strict inequality for nonconstant scalar curvature follows from \eqref{lie-s-identity} and the equivalence just proved. The criterion does not depend on the choice of solution $\theta_g$: two solutions differ by a Killing $1$-form by Lemma~\ref{kerlemma}, and every Killing field annihilates scalar curvature.
\end{proof}

The identity \eqref{lie-s-identity} also gives an integral version of the coincidence criterion: it suffices to assume $\int_M\Lie_{X_g}s_g\ddv\geq0$, without requiring a pointwise sign condition. Indeed, the integral must then vanish, forcing $s_g$ to be constant.

The identity \eqref{lie-s-identity} supplies an exact quantitative measure of the nonlocal part of the projected operator:
\begin{equation}\label{coincidence-gap}
 \|P_g(\Ric_g^0)-\Ric_g^0\|_{L^2(g)}^2
 =-\frac{n-2}{2n}\int_M\Lie_{X_g}s_g\ddv.
\end{equation}
 In particular, the coefficient on the right is $-1/6$ in dimension three. The comparison with the normalized Ricci velocity can also be expressed directly by
\[
 -2\T(g)=-2H_g+\frac2nP_g((s_g-\bar s_g)g).
\]
 These formulas distinguish the correction to the traceless Ricci operator from the difference between the two geometric velocities. They require no constant-rank hypothesis on the Killing kernel.

\begin{corollary}[Locally homogeneous trajectories]\label{homogeneous-coincidence}
 On the class of locally homogeneous metrics, the harmonic traceless Ricci velocity and the volume-normalized Ricci velocity coincide. Every locally homogeneous solution of the volume-normalized Ricci flow is therefore a solution of \eqref{HTRF} on its interval of existence, and conversely for a locally homogeneous solution of \eqref{HTRF}.
\end{corollary}
\begin{proof}
 The scalar curvature of a connected locally homogeneous Riemannian manifold is spatially constant. Apply Theorem~\ref{different} at each time.
\end{proof}

The theorem is a characterization at a fixed metric. Along a time-dependent family, the two equations coincide throughout an interval if and only if the scalar curvature is spatially constant at every time of that interval. Initial constancy alone need not persist (see \eqref{sprime}). The homogeneous case therefore provides a distinguished class in which the full nonlinear equations agree without requiring smallness of the initial metric or invertibility of $B_gB_g^*$ on all $1$-forms.

\subsection{A quantitative estimate for the velocity}
In the rest of the paper $n=3$ unless otherwise specified.
\begin{proposition}\label{almost}
 If $\Ric_g\geq0$, then
 \begin{equation}\label{twoSide}
 \frac19\int_M|\Ric_g^0|^2\ddv\leq\int_M|\T(g)|^2\ddv\leq\int_M|\Ric_g^0|^2\ddv.
 \end{equation}
 In particular, the squared $L^2$ norm of the flow velocity lies between $\frac49\int_M|\Ric_g^0|^2\ddv$ and $4\int_M|\Ric_g^0|^2\ddv$. These bounds require no hypothesis on Killing fields.
\end{proposition}
\begin{proof}
 The upper bound is the orthogonal projection estimate. The almost-Schur inequality of De Lellis and Topping \cite{DLT} in dimension three is
 \begin{equation}\label{AS}
 \int_M(s_g-\bar s_g)^2\ddv\leq24\int_M|\Ric_g^0|^2\ddv.
 \end{equation}
 For completeness, let $\Delta u=s_g-\bar s_g$ with zero mean. Integration by parts with $\delta_g\Ric_g^0=-ds_g/6$ gives
 \[
 \int_M(s_g-\bar s_g)^2\ddv=6\int_M\ip{\Ric_g^0}{(\nabla^2u)^0}\ddv.
 \]
 By the integrated Bochner formula,
 \[
 \int_M|(\nabla^2u)^0|^2\ddv=\tfrac23\int_M(\Delta u)^2\ddv-\int_M\Ric_g(\nabla u,\nabla u)\ddv.
 \]
 Cauchy--Schwarz proves \eqref{AS}. Using \eqref{testpair} and \eqref{AS}, we have
 \[
 \Big(\int_M|\Ric_g^0|^2\ddv\Big)^2\leq \|\T(g)\|_{L^2}^2\|H_g\|_{L^2}^2
 \leq9\|\T(g)\|_{L^2}^2\int_M|\Ric_g^0|^2\ddv.
 \]
 Division proves \eqref{twoSide} when the last integral is nonzero; otherwise the result is immediate.
\end{proof}

\subsection{Integral evolution identities}
Let $g(t)$ be a smooth solution, and define
\begin{equation}\label{energies}
 f=s_g-\bar s_g,\quad w=\divg_gX_g,\quad
 \mathcal E(g)=\int_M|\Ric_g^0|^2\ddv,\quad \mathcal F(g)=\int_M f^2\ddv.
\end{equation}
The function $w$ is independent of the choice of potential $X_g$, because Killing fields have zero divergence. From \eqref{elliptic}, the adjoint relation yields
\begin{equation}\label{fw}
 \int_M f w\ddv=6\int_M|B_g^*\theta_g|^2\ddv,
 \qquad \tr_g\T(g)=\tfrac12w.
\end{equation}
In particular $\partial_tdv_g=-\tfrac12w\,dv_g$.
\begin{proposition}\label{scalarEvol}
 Along \eqref{HTRF} the scalar curvature and the total scalar curvature satisfy
 \begin{align}\label{sprime}
 \partial_ts_g&=\tfrac12\Delta w+2\ip{\Ric_g^0}{\T(g)}+\tfrac13s_gw,\\\label{Sprime}
 \frac{d}{dt}S(g)&=2\|\T(g)\|_{L^2}^2-\|B_g^*\theta_g\|_{L^2}^2
 =2\mathcal E(g)-3\|B_g^*\theta_g\|_{L^2}^2.
 \end{align}
 Moreover,
 \begin{equation}\label{Fprime}
 \begin{split}
 \mathcal F'(g)={}&-\int_M\ip{df}{dw}\ddv+4\int_M f\ip{\Ric_g^0}{\T(g)}\ddv\\
 &+\tfrac23\bar s_g\int_Mfw\ddv+\tfrac16\int_Mf^2w\ddv.
 \end{split}
 \end{equation}
\end{proposition}
\begin{proof}
 For a variation $h$ the scalar curvature differential is $Ds_g(h)=-\Delta\tr_gh+\delta_g\delta_gh-\ip{\Ric_g}{h}$. If $B_gh=0$, the first two terms reduce to $-\tfrac12\Delta\tr_gh$. Substituting $h=-2\T(g)$ and $\tr_gh=-w$ gives \eqref{sprime}. Integrate it and include the variation of the volume form. Equations \eqref{fw} and $\ip{\Ric_g^0}{\T(g)}_{L^2}=\|\T(g)\|_{L^2}^2$ prove \eqref{Sprime}. Finally differentiate $\mathcal F$, using $\int_M f\ddv=0$ and $\partial_tdv_g=-w\,dv_g/2$. This gives \eqref{Fprime}.
\end{proof}

The projection formula applied to $H_g=\Ric_g^0+(f/3)g$ shows
\[
 B_g^*\theta_g=-(I-P_g)((f/3)g),\qquad \|B_g^*\theta_g\|_{L^2}^2\leq\tfrac13\mathcal F(g).
\]
Thus $S'\geq2\mathcal E-\mathcal F$. This is a sufficient condition for nondecrease when $\mathcal F\leq2\mathcal E$; the flow is not assumed to be a gradient ascent for $S$. At a constant-scalar-curvature metric, \eqref{sprime} gives $\partial_ts_g=2|\Ric_g^0|^2$; constant scalar curvature is not in general preserved.

\begin{proposition}\label{EvolE}
 Along the flow,
 \begin{equation}\label{Eprime}
 \begin{split}
 \mathcal E'(g)={}&-2\int_M|\nabla\Ric_g^0|^2\ddv+4\int_M\ip{\Riem_g\Ric_g^0}{\Ric_g^0}\ddv\\
 &+\tfrac12\int_Mw|\Ric_g^0|^2\ddv+\tfrac19\int_M|df|^2\ddv
 -\tfrac16\int_M\ip{df}{dw}\ddv.
 \end{split}
 \end{equation}
\end{proposition}
\begin{proof}
 The functional $\mathcal E$ is invariant under diffeomorphisms, so the Lie derivative in \eqref{RFform} contributes zero. Decompose the remaining velocity as $-2\Ric_g+v g$, where $v=2s_g/3-w$. Under Ricci flow the standard curvature evolution equations \cite{Hamilton} give
 \[
 \mathcal E'_{\rm RF}=-2\int_M|\nabla\Ric_g^0|^2\ddv+4\int_M\ip{\Riem_g\Ric_g^0}{\Ric_g^0}\ddv+\tfrac13\int_Ms_g|\Ric_g^0|^2\ddv.
 \]
 Indeed, in the evolution of $|\Ric_g^0|^2=|\Ric_g|^2-s_g^2/3$ the additional algebraic term is $4s_g|\Ric_g^0|^2/3$, and the volume form supplies $-s_g|\Ric_g^0|^2$. Under the conformal velocity $vg$, the traceless Ricci variation is $-\tfrac12(\nabla^2v)^0$. The metric and volume terms contribute $-v|\Ric_g^0|^2/2$. Integrating the Hessian term with the contracted Bianchi identity gives
 \[
 D\mathcal E_g(vg)=\tfrac16\int_M\ip{ds_g}{dv}\ddv-\tfrac12\int_Mv|\Ric_g^0|^2\ddv.
 \]
 Substitute $v=2s_g/3-w$ and add the two contributions.
\end{proof}

\subsection{A combined curvature functional}
For a $1$-form $\theta_g=X_g^\flat$, equation \eqref{elliptic} is
 \begin{equation}\label{Xeq}
 \Delta\theta_g+\tfrac12dw+\Ric_g(X_g,\cdot)=\tfrac13df.
 \end{equation}
Taking the positive divergence and commuting the Hodge Laplacian with $\delta_g$, we obtain
\begin{equation}\label{fweq}
 \Delta f=\tfrac92\Delta w+6\divg_g\big(\Ric_g(X_g,\cdot)^\sharp\big).
\end{equation}
Let $\psi$ be the mean-zero solution of
\[
 \Delta\psi=\divg_g\big(\Ric_g(X_g,\cdot)^\sharp\big).
\]
Then $f=\tfrac92w+6\psi$, and $\|d\psi\|_{L^2}\leq\|\Ric_g(X_g,\cdot)\|_{L^2}$. These identities are unchanged when a Killing field is added to $X_g$, since a Killing field preserves $s_g$ and $\divg_g(\Ric_g(K,\cdot)^\sharp)=0$.

\begin{corollary}\label{combined}
 For the curvature functional $\mathcal L(g)=\mathcal E(g)+\tfrac12\mathcal F(g)$ one has
 \begin{equation}\label{Lprime}
 \mathcal L'=-2\int_M|\nabla\Ric_g^0|^2\ddv-\tfrac1{27}\int_M|ds_g|^2\ddv+\mathcal R(g,X_g),
 \end{equation}
 where
 \begin{align*}
 \mathcal R(g,X_g)={}&4\int_M\ip{\Riem_g\Ric_g^0}{\Ric_g^0}\ddv+\tfrac12\int_Mw|\Ric_g^0|^2\ddv\\
 &+2\int_Mf\ip{\Ric_g^0}{\T(g)}\ddv+2\bar s_g\|B_g^*\theta_g\|_{L^2}^2\\
 &+\tfrac1{12}\int_M f^2w\ddv+\tfrac89\int_M\ip{df}{d\psi}\ddv.
 \end{align*}
\end{corollary}
\begin{proof}
 Combine \eqref{Eprime}, \eqref{Fprime}, and $dw=\tfrac29df-\tfrac43d\psi$. Use \eqref{fw} for the term containing $\bar s_g$.
\end{proof}
The leading dissipative part of the combined curvature functional is explicit. Controlling the remaining terms, in particular uniformly in the presence of emerging Killing fields, is a natural energy-estimate problem. No unconditional sign of $\mathcal L'$ is used in the stability proofs below.

\subsection{The restricted variational defect and the flow velocity}\label{subsec:defect}
The natural quantity measuring the failure of harmonic criticality for the Einstein--Hilbert functional is the dual norm of its restricted differential. In our companion manuscript \cite{PinchingNote} this quantity was used to express an integral criterion for the existence of harmonic critical metrics. We now relate it to the full projected evolution, including at metrics of nonconstant scalar curvature.

\begin{definition}\label{def:defect}
 For a smooth metric $g$, its harmonic variational defect is
 \begin{equation}\label{defect}
  \mathcal N(g)=\sup_{0\ne h\in V_g\cap C^\infty}
       \frac{|DS_g(h)|}{\|h\|_{L^2(g)}}.
 \end{equation}
 A metric is \emph{harmonically critical} for $S$ if $\mathcal N(g)=0$.
\end{definition}
The smooth subspace in \eqref{defect} is dense in the closed $L^2$ space $V_g$: approximate an arbitrary tensor by smooth tensors and apply the bounded projection \eqref{Proj}, which preserves smoothness. Thus \eqref{varS} and the Riesz representation theorem give
\begin{equation}\label{defect-riesz}
 \mathcal N(g)=\left\|P_g\left(\Ric_g-\tfrac12s_gg\right)\right\|_{L^2(g)}.
\end{equation}

\begin{proposition}[Normalized Ricci direction and harmonic criticality]\label{prop:var-rigidity}
 On a closed connected $n$-manifold, $n\geq3$, the admissible direction $h_g=-2H_g$ satisfies
 \begin{equation}\label{var-normalized}
 DS_g(h_g)=2\int_M|\Ric_g^0|^2\ddv-
 \frac{n-2}{n}\int_M(s_g-\bar s_g)^2\ddv.
 \end{equation}
 Moreover $\mathcal N(g)=0$ if and only if $g$ is a Ricci soliton, that is, for some smooth vector field $Y$,
 \begin{equation}\label{var-soliton}
  \Ric_g-\tfrac12\Lie_Yg=\frac{\bar s_g}{n}g.
 \end{equation}
 In dimension three the following properties are equivalent: harmonic criticality, stationarity for \eqref{HTRF}, and constant sectional curvature.
\end{proposition}
\begin{proof}
 The membership $H_g\in V_g$ was shown in \eqref{test}. Write $f=s_g-\bar s_g$. Then $H_g=\Ric_g^0+(f/n)g$, and $\int_M f\ddv=0$. Substituting $h_g=-2H_g$ in \eqref{varS} gives
 \[
 DS_g(h_g)=2\|H_g\|_{L^2}^2-\int_M f^2\ddv
 =2\int_M|\Ric_g^0|^2\ddv-\frac{n-2}{n}\int_M f^2\ddv.
 \]
 By \eqref{defect-riesz} and \eqref{split}, harmonic criticality is equivalent to
 \[
  \Ric_g-\tfrac12s_gg=B_g^*Y^\flat+cg
 \]
 for some smooth $Y$ and constant $c$. Taking the trace and integrating gives $c=-(n-2)\bar s_g/(2n)$; the pointwise trace then gives $s_g-\divg_gY=\bar s_g$. Substitution proves \eqref{var-soliton}, and taking its trace reverses the argument. This variational characterization is also developed in \cite{HVP,PinchingNote}. By Ivey's classification \cite{Ivey}, compact three-dimensional Ricci solitons have constant sectional curvature. Theorem~\ref{stationary} gives the equivalence with stationarity of the projected flow. Conversely an Einstein metric is harmonically critical directly by \eqref{varS}.
\end{proof}
In particular, at a harmonically critical metric the equality $\int_M|\Ric_g^0|^2\ddv=(n-2)/(2n)\int_M(s_g-\bar s_g)^2\ddv$ follows from \eqref{var-normalized}. Vanishing in this one admissible direction alone is not the definition of harmonic criticality. The stationarity proof of Theorem~\ref{stationary} does not need the soliton classification.

\begin{theorem}[Exact defect identity]\label{thm:defect}
 On every closed Riemannian three-manifold one has
 \begin{equation}\label{defect-general}
  \mathcal N(g)^2=\frac94\|\T(g)\|_{L^2}^2-
       \frac54\int_M|\Ric_g^0|^2\ddv+
       \frac1{12}\int_M(s_g-\bar s_g)^2\ddv.
 \end{equation}
 Along a smooth solution of \eqref{HTRF}, equivalently,
 \begin{equation}\label{defect-speed-general}
  \mathcal N(g)^2=\frac9{16}\|\partial_tg\|_{L^2}^2-
       \frac54\mathcal E(g)+\frac1{12}\mathcal F(g).
 \end{equation}
 If $s_g$ is constant, then the three defects agree:
 \begin{equation}\label{defect-speed}
  \mathcal N(g)^2=\int_M|\Ric_g^0|^2\ddv
         =\tfrac14\|\partial_tg\|_{L^2}^2.
 \end{equation}
 The last equality can also be interpreted as the squared norm of the prescribed initial velocity, without presupposing existence of a smooth trajectory through $g$.
\end{theorem}
\begin{proof}
 Since $P_gH_g=H_g$ and $P_gg=0$, the relation $\Ric_g^0=H_g-(f/3)g$ gives
 \[
 P_g(fg)=3(H_g-\T(g)).
 \]
 On the other hand $\Ric_g-\tfrac12s_gg=H_g-(f/2)g-(\bar s_g/6)g$. Hence
 \begin{equation}\label{defect-linear-combo}
 P_g(\Ric_g-\tfrac12s_gg)=\tfrac32\T(g)-\tfrac12H_g.
 \end{equation}
 Squaring in $L^2$ and using \eqref{testpair} together with
 $\|H_g\|_{L^2}^2=\mathcal E(g)+\mathcal F(g)/3$ gives \eqref{defect-general}.
 Substitution of \eqref{HTRF} yields \eqref{defect-speed-general}. If $s_g$ is constant, $\Ric_g^0\in V_g$, so $\T(g)=H_g=\Ric_g^0$, proving \eqref{defect-speed}.
\end{proof}
The identity \eqref{defect-speed} connects a dual norm from constrained variational theory, an integral curvature defect, and the actual velocity of a second-order geometric flow. It will be used in Section~\ref{sec:pinching} to express an existence criterion for a stationary metric and to interpret explicit homogeneous trajectories. No fixed-rank assumption on $B_g^*$ is used in this subsection.

\section{Local well-posedness and the rank-changing projection}\label{sec:local}
\subsection{Principal symbol and DeTurck modification}
We first work near a smooth metric $g_0$ with no nonzero Killing vector fields. Then $A_g$ is invertible for all sufficiently close metrics. Fix a smooth background $b$ and set
\begin{equation}\label{W}
 W(g,b)^k=g^{ij}(\Gamma^k_{ij}(g)-\Gamma^k_{ij}(b)),\qquad
 Q(g;b)=-2\T(g)+\Lie_{W(g,b)}g.
\end{equation}
The principal symbol is computed with the convention $\nabla\mapsto i\xi$. In dimension three the symbol of the Bianchi operator is
\[
 \sigma_\xi(B_g)h=-i h(\xi^\sharp,\cdot)+\tfrac i2\tr_gh\,\xi,
\]
 and that of the adjoint is
\[
 \sigma_\xi(B_g^*)\theta=\tfrac i2(\xi\otimes\theta+\theta\otimes\xi)-\tfrac i2\ip{\xi}{\theta}g.
\]
Their composition and its inverse are
\begin{align*}
 \sigma_\xi(A_g)\theta&=\tfrac12|\xi|^2\theta+\tfrac14\ip{\xi}{\theta}\xi,\\
 \sigma_\xi(A_g^{-1})\eta&=\frac{2\eta}{|\xi|^2}-\frac{2\ip{\xi}{\eta}\xi}{3|\xi|^4}.
\end{align*}
The leading symbol of the variation of $s_g$ is $|\xi|^2\tr_gh-h(\xi^\sharp,\xi^\sharp)$. Differentiating $A_g\theta_g=-ds_g/6$ gives
\[
 D\theta_g(h)=-A_g^{-1}\big(\tfrac16dDs_g(h)+(DA_g(h))\theta_g\big).
\]
At a fixed smooth metric, the term $(DA_g(h))\theta_g$ has at most two derivatives of $h$. After applying $B_g^*A_g^{-1}$ it contributes order at most one. Likewise, the variation of $B_g^*$ acting on the fixed $\theta_g$ contributes at most order one. It follows that the second-order symbol of $D(2B_g^*\theta_g)$ is
\[
 \frac{4}{9|\xi|^2}\big(|\xi|^2\tr_gh-h(\xi^\sharp,\xi^\sharp)\big)
 \left(\xi\otimes\xi-\tfrac12|\xi|^2g\right).
\]
The variation of $W$ has principal part $-(B_gh)^\sharp$. The DeTurck term cancels the mixed second derivatives of the Ricci variation. In particular,
\[
 \sigma_\xi\big(D(-2\Ric_g^0+\Lie_Wg)\big)h=-|\xi|^2h+\tfrac23\big(|\xi|^2\tr_gh-h(\xi^\sharp,\xi^\sharp)\big)g.
\]
Adding these symbols proves the following theorem.
\begin{theorem}\label{symbolthm}
 At a smooth metric where $A_g$ is invertible, the principal symbol of the linearization of \eqref{W} is
 \begin{equation}\label{fullsymbol}
 \begin{split}
 \sigma_\xi(DQ_g)h={}&-|\xi|^2h+\frac{4}{9|\xi|^2}\big(|\xi|^2\tr_gh-h(\xi^\sharp,\xi^\sharp)\big)\\
 &\hspace{35mm}\cdot(\xi\otimes\xi+|\xi|^2g).
 \end{split}
 \end{equation}
 Its spectrum is $-|\xi|^2$ of multiplicity five and $-|\xi|^2/9$ of multiplicity one. Hence $-DQ_g$ is normally elliptic. The symbol admits a uniformly positive definite, degree-zero symmetrizer.
\end{theorem}
\begin{proof}
 Put $e=\xi/|\xi|$, $k_\xi=g+e\otimes e$, and $\ell_\xi(h)=\tr_gh-h(e^\sharp,e^\sharp)$. Since $\ell_\xi(k_\xi)=2$, the operator $R_\xi h=\tfrac12\ell_\xi(h)k_\xi$ is a projection. Formula \eqref{fullsymbol} reads
 \[
 \sigma_\xi(DQ_g)=-|\xi|^2(I-\tfrac89R_\xi).
 \]
 The two eigenspaces are $\ker\ell_\xi$ and $\mathbb Rk_\xi$. For complexified tensors use the Hermitian product
 \[
 (h,k)_\xi=\ip{(I-R_\xi)h}{(I-R_\xi)k}+\ip{R_\xi h}{R_\xi k}.
 \]
 It is uniformly equivalent to the original product for unit covectors, and
 \[
 (\sigma_\xi(DQ_g)h,h)_\xi=-|\xi|^2\big(|(I-R_\xi)h|^2+\tfrac19|R_\xi h|^2\big)
 \leq-\tfrac19|\xi|^2(h,h)_\xi.
 \]
 This proves normal ellipticity and the asserted symmetrizer.
\end{proof}
\begin{remark}
 The symbol need not be negative definite in the original tensor product. For example, $\ip{\sigma_\xi(DQ_g)g}{g}=5|\xi|^2/9>0$. Normal ellipticity and the parameter-dependent elliptic calculus, rather than a strong Legendre inequality in the original product, provide the parabolic framework.
\end{remark}

\subsection{Smooth regularization and local existence}
The possible presence of Killing fields requires a separate argument. Fix a smooth metric $b$ and denote by $\Pi_b$ the $L^2(b)$ orthogonal projection on $\ker B_b^*$. Define, near $b$,
\begin{equation}\label{regA}
 \widetilde A_g=A_g+\Pi_b,\quad
 \widetilde\theta_g=-\tfrac16\widetilde A_g^{-1}ds_g,\quad
 \widetilde\T_b(g)=\Ric_g^0-B_g^*\widetilde\theta_g.
\end{equation}
Here the finite-rank operator is fixed, acting on covariant $1$-forms; it is not the projection on the possibly changing kernel of $A_g$. At $b$ the operator $\widetilde A_b$ is elliptic and invertible. For integer $m\geq6$, its inverse maps $H^{m-3}(T^*M)$ to $H^{m-1}(T^*M)$. The map $g\mapsto A_g$ is smooth as a map into $\mathcal L(H^{m-1},H^{m-3})$: its coefficients involve up to two derivatives of $g$. Sobolev multiplication and smooth inversion of positive definite matrices establish this assertion. The inverse mapping theorem for bounded invertible operators gives an open $H^m$-neighborhood $\mathcal U_b$ where $\widetilde A_g^{-1}$ is smooth and uniformly bounded in this operator norm. Since $ds_g\in H^{m-3}$, we conclude that
\begin{equation}\label{Qsmooth}
 \widetilde Q(g;b):=-2\widetilde\T_b(g)+\Lie_{W(g,b)}g\in C^\infty(\mathcal U_b,H^{m-2}).
\end{equation}
At each smooth metric in this neighborhood the proof of Theorem~\ref{symbolthm} applies to $D\widetilde Q$ without change, because $\Pi_b$ is smoothing and independent of $g$. In particular the linearization at $b$ is a classical pseudodifferential operator of order two and is normally elliptic with the symbol \eqref{fullsymbol}.

\begin{lemma}\label{symlemma}
 Let $G$ be a compact subgroup of the isometry group of $b$. Suppose that
 \begin{equation}\label{Kcondition}
 (\ker B_b^*)^G=\{0\},
 \end{equation}
 where the superscript means invariance under pullback by every element of $G$. Then for all $G$-invariant metrics $g\in\mathcal U_b$, $\widetilde\T_b(g)=\T(g)$. If $b$ has no Killing fields, the conclusion holds for every $g\in\mathcal U_b$.
\end{lemma}
\begin{proof}
 The operators $A_g$ and $\Pi_b$ commute with the action of $G$ when $g$ is invariant. Uniqueness of the regularized elliptic solution shows that $\widetilde\theta_g$ is $G$-invariant. Condition \eqref{Kcondition} gives $\Pi_b\widetilde\theta_g=0$, so $A_g\widetilde\theta_g=-ds_g/6$. Proposition~\ref{explicit} yields the equality. The last assertion is the case $G=\{\Id\}$.
\end{proof}

We recall the analytic framework used here and in Section~\ref{sec:stability}. Let $E_0=H^{m-2}(S^2T^*M)$ and $E_1=H^m(S^2T^*M)$. Normal ellipticity of a classical second-order pseudodifferential operator $L$ on a compact manifold gives parameter ellipticity of $\zeta-L$ in a sector containing the positive real axis. The parameter-dependent calculus (see, e.g., \cite{DenkSeiler}) gives the resolvent estimate
\begin{equation}\label{resolvent}
 |\zeta|\|h\|_{E_0}+\|h\|_{E_1}\leq C\|(\zeta-L)h\|_{E_0}
\end{equation}
 for sufficiently large $|\zeta|$ in a sector $|\arg\zeta|\leq\pi/2+\epsilon$ for some $\epsilon>0$, together with invertibility there. Equivalently, one can construct the parameter-dependent inverse of the matrix principal symbol, then recursively construct a parametrix; the smoothing remainder is removed for large parameter by a Neumann series. Thus $L$ with domain $E_1$ generates a strongly continuous analytic semigroup on $E_0$. Its resolvent is compact by the Rellich embedding. For invariant spaces $E_j^G$, the group averaging projection commutes with the linearization at an invariant background; hence these assertions also hold on $E_j^G$.

For clarity, we use the time-H\"older maximal-regularity setting rather than continuous maximal regularity on the Hilbert space $E_0$. In Example~3 of \cite{PSZ}, for any $0<\rho<1$ the linear solution spaces are the bounded uniformly continuous time-H\"older spaces with the scaled seminorm
\[
 [f]_{\rho,*}=\sup_{0<2a\leq T}a^\rho[f]_{C^\rho([a,2a];E_0)}
\]
 and the little-H\"older condition $a^\rho[f]_{C^\rho([a,2a];E_0)}\to0$ as $a\downarrow0$. The solution space controls both $u$ with values in $E_1$ and $u_t$ with values in $E_0$ with the corresponding seminorms. Its trace space is $E_1$ itself. As stated there, analytic semigroup generation suffices for the linear maximal-regularity hypotheses in this setting; a $C^2$ nonlinear map $E_1\to E_0$ satisfies the local nonlinear solvability assumption (see also \cite[Chs.~4, 8]{Lunardi}). This is precisely the fully nonlinear setting of \eqref{Qsmooth}. The use of Sobolev spaces as the spatial Banach pair does not require continuous maximal regularity on a reflexive space.

\begin{theorem}\label{localThm}
 Let $(M^3,g_0)$ be a closed smooth Riemannian manifold, and let $G$ be a compact subgroup of its isometries satisfying $(\ker B_{g_0}^*)^G=\{0\}$. Then \eqref{HTRF} has a smooth short-time solution with initial metric $g_0$, unique among smooth $G$-invariant solutions. In particular, if $g_0$ has no nonzero Killing fields, the solution is unique without a symmetry restriction.
\end{theorem}
\begin{proof}
 Take $b=g_0$. The regularized equation $\partial_t\widehat g=\widetilde Q(\widehat g;b)$ is a smooth fully nonlinear equation $E_1\to E_0$ with sectorial linearization at $b$. The local theory just described gives a solution continuous into $E_1$, continuously differentiable into $E_0$, and with the time-H\"older regularity on its existence interval. This solution is $G$-invariant by equivariance and uniqueness. Lemma~\ref{symlemma} therefore identifies it with a solution of the original DeTurck equation.

 Spatial regularity for smooth initial data follows by the parameter argument given below in Lemma~\ref{smoothlemma}; smoothness in time follows from the equation and the same argument in successive spatial norms. Alternatively, local existence in each higher Sobolev pair, uniqueness and positive-time smoothing give regularity at the initial time. Solve
 \[
 \partial_t\varphi_t=-W(\widehat g(t),b)\circ\varphi_t,\qquad \varphi_0=\Id_M.
 \]
 Naturality of $P_g$ under pullback gives $g(t)=\varphi_t^*\widehat g(t)$ as a solution of \eqref{HTRF}. The vector field and the diffeomorphisms are equivariant with respect to $G$.

 For uniqueness, given a smooth solution $g(t)$ of the geometric equation, solve the time-dependent harmonic map heat equation $\partial_t F_t=\tau_{g(t),b}(F_t)$ with $F_0=\Id_M$. For short time $F_t$ is a diffeomorphism and $(F_t^{-1})^*g(t)$ solves the DeTurck equation with the fixed background $b$; this is the usual DeTurck identity \cite{DeTurck}. For an invariant solution the map $F_t$ is equivariant by uniqueness of the harmonic map heat equation. The resulting metric solves the same regularized parabolic equation, so is unique. The ODE for the inverse diffeomorphism then proves uniqueness of the original solution. Repeating the argument yields uniqueness throughout any common interval of smooth existence.
\end{proof}

\begin{lemma}\label{smoothlemma}
 For the regularized equation \eqref{Qsmooth}, solutions obtained in the above Sobolev setting are smooth for positive time. Moreover, if a solution converges exponentially in $H^m$ to a smooth equilibrium $b_*$ in the regularization neighborhood, then for every $r\geq0$ it converges exponentially in $H^{m+r}$ (for $t\geq1$), with possibly different constants. The same statements hold with a smooth finite-dimensional moving background, as in \eqref{movingeq} below.
\end{lemma}
\begin{proof}
 We give details of the spatial parameter argument to account for the nonlocal elliptic constraint. On a fixed short interval $[t_0,t_0+\ell]$, let $\Phi_a$ be the flow of a smooth vector field $Y$, and choose $\chi\in C^\infty([0,\ell])$ with $\chi(0)=0$ and $\chi(\ell)=1$. For the deviation $v(t)=g(t)-b_*$ put $v_a(\tau)=\Phi_{a\chi(\tau)}^*v(t_0+\tau)$. The equation for $v_a$ is obtained by conjugating the equation for $v$ and adding $a\chi'(\tau)\Lie_Yv_a$. Conjugation of the geometric operators amounts to replacing $b$ and $b_*$ by their pullbacks, and $\Pi_b$ by its conjugate under pullback. The latter is the orthogonal projection for the transported background and depends smoothly on the parameters (it has a finite smooth basis). The coefficient maps and elliptic inverses in \eqref{regA} consequently depend smoothly on $a,\tau$ as operators on the stated Sobolev spaces; the added term is first order. This avoids differentiating a general pullback operator in the norm of $\mathcal L(H^m,H^m)$. For a moving background the same conjugation transports the finite-dimensional family and its defining orthogonality equations, which depend smoothly on the parameters by the implicit function theorem.

 In the time-H\"older maximal-regularity spaces, the derivative of the transformed equation and initial trace with respect to the unknown is an isomorphism at a stationary solution by linear maximal regularity. It remains so for sufficiently small perturbations by openness of invertibility. The implicit function theorem yields a smooth solution map in $a$ and in the initial datum on a fixed interval; the transformed deviation is zero when its initial datum is zero. For local smoothing about a general solution one may first shorten the interval and freeze the linearization at the initial metric, using local maximal regularity and continuity of the derivative of the nonlinear map. At positive times the same argument can be restarted. At the endpoint of the interval, differentiation $j$ times in $a$ gives $\Lie_Y^jv$ in $H^m$. In the small neighborhood of the stationary solution, bounded derivatives of the solution map give
 \[
 \|\Lie_Y^jv(t_0+\ell)\|_{H^m}\leq C_j\|v(t_0)\|_{H^m},
 \]
 since the derivative in $a$ vanishes for zero initial deviation. One can use compositions of several such parameterized flows to bound all mixed Lie derivatives. Choose finitely many smooth vector fields spanning each tangent space, using local coordinate fields and a partition of unity. Control of these mixed derivatives gives the $H^{m+j}$ estimate. For a solution converging to $b_*$ the interval length and the constants are independent of sufficiently large $t_0$, because the initial deviations lie in one small ball in $H^m$. Applying the endpoint estimates on successive intervals gives the asserted higher-order exponential bounds. Smooth initial data can also be treated by the same solution-map argument on the initial interval, with the pullback parameter constant in time and the initial datum varying smoothly in the parameter in every finite Sobolev order. Time derivatives then follow from the equation.
\end{proof}

\subsection{The finite-dimensional correction at a symmetric metric}\label{subsec:rank}
The regularization \eqref{regA} does not in general coincide with the original projection. We now describe the rank-changing part exactly. This also explains why an estimate for the actual projected tensor is more useful than an estimate for the inverse $A_g^\dagger$ alone.

Fix a smooth background $b$ and write $\mathfrak k_b$ for its Killing vector fields. Use vector fields as the domain of $D_g X=B_g^*X^{\flat_g}=\tfrac12 C_g\Lie_Xg$. Let $\mathfrak k_b^\perp$ be the fixed $L^2(b)$ orthogonal complement in vector fields, with $H^1$ regularity when $D_g$ acts. On this complement, the first-order elliptic estimate for $D_b$ and its injectivity give
\begin{equation}\label{korn}
 \|X\|_{H^1(b)}\leq C\|D_bX\|_{L^2(b)},\qquad X\perp_b\mathfrak k_b.
\end{equation}
The same inequality holds uniformly for $D_g$ if $\|g-b\|_{C^1}$ is sufficiently small, by perturbation of the coefficients. Let $\widehat P_g$ denote the $L^2(g)$ orthogonal projection onto the complement of the closed subspace
\[
 \mathbb Rg+D_g(\mathfrak k_b^\perp\cap H^1).
\]
At $g=b$, $\widehat P_b=P_b$. The regular part $\widehat P_g$ can be constructed without changing the domain of an inverse: for given $z\in L^2$, solve on the fixed complement the coercive variational problem
\begin{equation}\label{weak}
 \ip{D_gX}{D_gY}_{L^2(g)}=\ip{z}{D_gY}_{L^2(g)},\qquad Y\perp_b\mathfrak k_b.
\end{equation}
Then $\widehat P_gz=z-D_gX-\ip{z}{g}_{L^2(g)}g/\|g\|_{L^2(g)}^2$. The orthogonality of $g$ to $D_gX$ follows from $B_gg=0$. The coercivity in \eqref{korn} and Lax--Milgram give
\begin{equation}\label{Pdiff}
 \|\widehat P_g-P_b\|_{\mathcal L(L^2(b),L^2(b))}\leq C\|g-b\|_{C^1}.
\end{equation}
Indeed, the bilinear and linear forms in \eqref{weak}, and their differences from the corresponding forms at $b$, are bounded by the appropriate product of $H^1$ and $L^2$ norms, with the difference carrying the factor $\|g-b\|_{C^1}$. Subtract the equations and use uniform coercivity. The finite trace projection has the same perturbation estimate.

For smooth metrics, elliptic regularity also gives smooth dependence of $\widehat P_g$ on $g$ in fixed Sobolev operator scales of compatible regularity. One way to see this is to solve \eqref{weak} by adjoining a finite-dimensional Lagrange multiplier for the constraints $X\perp_b\mathfrak k_b$; its elliptic block is invertible at $b$ and its inverse is smooth by the inverse mapping theorem. Along smooth one-parameter families this argument works in every fixed Sobolev scale.

Define
\begin{equation}\label{Uspace}
 U_g=\widehat P_g D_g(\mathfrak k_b).
\end{equation}
Its dimension is at most $\dim\mathfrak k_b$, and $U_g\subset\im\widehat P_g$. If $\Pi_{U_g}$ denotes the $L^2(g)$ orthogonal projection onto it, then
\begin{equation}\label{Psplit}
 P_g=\widehat P_g-\Pi_{U_g}.
\end{equation}
This follows by decomposing the full image of $D_g$ into the already removed closed subspace and its orthogonal finite-dimensional correction. The rank of $U_g$ can change; in particular $U_b=0$. Neither smoothness nor operator-norm continuity of $\Pi_{U_g}$ can be inferred from its finite rank.

\begin{remark}\label{discontinuous}
 On the round sphere, the projection $P_g$ on arbitrary tensors can indeed be discontinuous in operator norm. Let $K$ be a Killing field of $b$ and $g_t=e^{tu}b$, with $K(u)\not\equiv0$. Then $B_{g_t}^*K^{\flat_{g_t}}=-tK(u)g_t/4$, so $P_{g_t}(K(u)g_t)=0$ for $t\ne0$. At $b$, $P_b(K(u)b)\ne0$: if $K(u)b$ were in $\im B_b^*$, its preimage under $C_b$ would be a pure trace Lie derivative, with conformal Killing factor proportional to $K(u)$. Choose $u$ to be a second spherical harmonic, so $K(u)$ is a nonzero second harmonic and not a conformal Killing factor. The latter factors on the round sphere are first spherical harmonics, by the infinitesimal conformal scalar curvature identity. Thus continuity of the entire projection is not a suitable hypothesis at $b$. The projected curvature may nevertheless have a better regularity, as shown next.
\end{remark}

\subsection{Cancellation at a space form}\label{subsec:cancellation}
From now on in this subsection let $b=\bar g$ be a space form of curvature $\kappa_0$, and set $J_bh=D_b\Ric^0(h)$. We first establish the cancellation responsible for the improved remainder. The required commutators and decompositions are classical \cite{Besse,BE,Delay}; we use them explicitly.

\begin{lemma}\label{selfadjoint}
 The operator $\mathcal D_b=C_bP_bJ_b$ is formally self-adjoint on smooth symmetric tensors. It commutes with pullbacks by isometries of $b$ and hence with $\Lie_K$ for each Killing vector field $K$ of $b$. In particular,
 \begin{equation}\label{cancel}
 \ip{J_bh}{P_b C_b(\Lie_Kh)}_{L^2(b)}=0
 \quad\text{for every smooth }h\text{ and }K\in\mathfrak k_b.
 \end{equation}
\end{lemma}
\begin{proof}
 The tensor $\mathcal D_bh$ is divergence-free, since $\delta_b C_bP_b=B_bP_b=0$. Naturality of curvature and $\Ric_b^0=0$ give $J_b(\Lie_Yb)=0$. Thus the image of $\mathcal D_b$ is orthogonal to the diffeomorphism directions and the operator vanishes on those directions. The York decomposition allows one to write any smooth symmetric tensor as a sum of a TT-tensor, a Lie derivative, and $ub$ for a smooth function $u$; no orthogonality of the last two summands is needed.

 On the TT-subspace, the Ricci variation is $J_bh=\tfrac12(\Delta_L-4\kappa_0)h$, which is again TT by the Lichnerowicz commutators. Therefore $\mathcal D_b$ is self-adjoint there. It remains to test the bilinear form on conformal variations and the cross terms. For $-\Delta u=\nu u$ with $\nu>0$,
 \[
 J_b(ub)=-\tfrac12(\nabla^2u)^0,\qquad Ds_b(ub)=2(\nu-3\kappa_0)u.
 \]
 Differentiating $B_g\Ric_g^0=-ds_g/6$ at $b$ gives $B_bJ_bh=-dDs_b(h)/6$. Formula \eqref{Aform} on exact forms at $b$ gives $A_bdu=(3\nu/4-2\kappa_0)du$. The coefficient is positive for all nonconstant eigenfunctions (for $\kappa_0>0$ use the Lichnerowicz bound $\nu\geq3\kappa_0$). Consequently
 \[
 P_bJ_b(ub)=-\tfrac12(\nabla^2u)^0-B_b^*d\left(-\frac{4(\nu-3\kappa_0)}{9\nu-24\kappa_0}u\right),
 \]
 and its trace equals $2\nu(\nu-3\kappa_0)u/(9\nu-24\kappa_0)$. Thus
 \begin{equation}\label{scalarbilinear}
 \ip{\mathcal D_b(ub)}{vb}_{L^2(b)}=-\frac{\nu(\nu-3\kappa_0)}{9\nu-24\kappa_0}\int_Muv\,dv_b
 \end{equation}
 for every $v$. Constant conformal variations give zero. This real spectral multiplier is symmetric on functions. The cross terms with TT-tensors vanish, since the TT image is TT, while the conformal image consists of Hessian and pure trace tensors. This proves self-adjointness on the entire tensor space using the decomposition above. Isometry equivariance follows from the naturality of $C_b,P_b,J_b$. Since $\Lie_K$ is skew-adjoint for the fixed $L^2(b)$ product,
 \[
 \ip{\mathcal D_bh}{\Lie_Kh}=\ip{h}{\mathcal D_b\Lie_Kh}=\ip{h}{\Lie_K\mathcal D_bh}=-\ip{\Lie_Kh}{\mathcal D_bh}.
 \]
 For real tensors this is zero, proving \eqref{cancel}.
\end{proof}

\begin{theorem}\label{remainder}
 Let $b$ be a closed three-dimensional space form. There are constants $c,C>0$ depending only on $b$ such that if $g=b+h$ is a smooth metric with $\delta_bh=0$ and $\|h\|_{C^1(b)}<c$, then
 \begin{equation}\label{rem}
 \|\T(b+h)-P_bJ_bh\|_{L^2(b)}\leq C\|h\|_{C^1(b)}\|h\|_{H^2(b)}.
 \end{equation}
 In particular, the restriction of $\T$ to the divergence-free affine slice is Fr\'echet differentiable at $b$ as a map from $H^m$ to $L^2$, $m\geq 5$, with derivative $P_bJ_b$. The bound is uniform across changes in the dimension of $\ker B_g^*$.
\end{theorem}
\begin{proof}
 In fixed background coordinates, $\Ric_g$ is a smooth expression in $g,g^{-1},\partial g,\partial^2g$, affine in the second derivatives and quadratic in first derivatives. Taylor expansion around the fixed smooth $b$ gives
 \begin{equation}\label{curvrem}
 \|\Ric_g^0-J_bh\|_{L^2(b)}\leq C\|h\|_{C^1(b)}\|h\|_{H^2(b)}.
 \end{equation}
 The term involving two derivatives is bounded by $C\|h\|_{C^0}\|h\|_{H^2}$, the quadratic first-derivative terms by $C\|h\|_{C^1}\|h\|_{H^1}$, and the smooth lower-order remainders by the same right-hand side. By \eqref{Pdiff} the regular part satisfies the desired estimate with $\widehat P_g$ in place of $P_g$.

 For $K\in\mathfrak k_b$ write $v_K=\Lie_Kh$. Since $K$ is Killing and $\delta_bh=0$, one has $\delta_bv_K=0$ and $\ip{v_K}{b}_{L^2(b)}=0$. From \eqref{traceRev} and the orthogonal decomposition at $b$, there is a uniform lower bound
 \begin{equation}\label{lowerv}
 \|P_bC_bv_K\|_{L^2(b)}\geq c_0\|v_K\|_{L^2(b)}.
 \end{equation}
 Indeed, the left-hand side is the distance from $C_bv_K$ to $\im B_b^*+\mathbb Rb=C_b(\im\delta_b^*+\mathbb Rb)$. Invertibility of $C_b$ bounds this distance below by a fixed constant times the distance from $v_K$ to $\im\delta_b^*+\mathbb Rb$, which equals its norm. By \eqref{Pdiff} and pointwise smoothness of $C_g$ this estimate persists for $\widehat P_gC_gv_K$ with a smaller positive constant, also in $L^2(g)$.

 Since $\Lie_Kb=0$, the defining vector of $U_g$ is exactly $\tfrac12\widehat P_gC_gv_K$. The cancellation \eqref{cancel}, the equivalence and perturbation estimates for the $L^2$ products, \eqref{curvrem}, and \eqref{Pdiff} yield
 \[
 |\ip{\Ric_g^0}{\widehat P_gC_gv_K}_{L^2(g)}|\leq C\|h\|_{C^1(b)}\|h\|_{H^2(b)}\|v_K\|_{L^2(b)}.
 \]
 The lower bound \eqref{lowerv} then implies the same estimate with the last factor replaced by a constant times $\|\widehat P_gC_gv_K\|_{L^2(g)}$. Taking the supremum over unit vectors in $U_g$ gives
 \begin{equation}\label{finiteRem}
 \|\Pi_{U_g}\Ric_g^0\|_{L^2(g)}\leq C\|h\|_{C^1(b)}\|h\|_{H^2(b)}.
 \end{equation}
 Combine this with \eqref{Psplit} and the regular-part estimate. The same proof extends to $H^m$ metrics by the weak construction and the Sobolev multiplication estimates (or directly by interpreting the curvature in $H^{m-2}$). The remainder is $O(\|h\|_{H^m}^2)$, proving the asserted differentiability on the slice.
\end{proof}

\subsection{Directional asymptotics and splitting of the Killing kernel}
The previous theorem is a uniform low-norm statement. For fixed smooth directions on the slice, stronger directional asymptotics follow without any assumption of a nondegenerate splitting.
\begin{corollary}\label{directional}
 Let $\delta_bh=0$ for a fixed smooth tensor $h$ and put $g_\varepsilon=b+\varepsilon h$. For every fixed $r\geq0$,
 \begin{equation}\label{dir}
 \T(g_\varepsilon)=\varepsilon P_bJ_bh+O_h(\varepsilon^2)\quad\text{in }H^r.
 \end{equation}
 The constant may depend on $h$ and $r$.
\end{corollary}
\begin{proof}
 Let $\mathfrak k_h=\{K\in\mathfrak k_b:\Lie_Kh=0\}$. Such fields remain Killing for $g_\varepsilon$. By \eqref{lowerv}, the map $K\mapsto P_bC_b\Lie_Kh$ is injective on the fixed complement of $\mathfrak k_h$ in $\mathfrak k_b$. The vectors $\widehat P_{g_\varepsilon}C_{g_\varepsilon}\Lie_Kh$ for a basis of that complement form a smooth family in every $H^r$, linearly independent also at $\varepsilon=0$. For $\varepsilon\ne0$ they span $U_{g_\varepsilon}$, by \eqref{Uspace}. Their Gram matrix is invertible up to $\varepsilon=0$, and their limiting space is $P_bC_b\Lie_{\mathfrak k_b}h$. By \eqref{cancel}, $J_bh$ is orthogonal to this limiting space. Since $\Ric_{g_\varepsilon}^0=\varepsilon J_bh+O_h(\varepsilon^2)$, the finite-dimensional projected curvature is $O_h(\varepsilon^2)$ in $H^r$. Smoothness of the regular part completes the proof.
\end{proof}

For comparison with the small-eigenvalue description, call a smooth direction $h$ nondegenerate for the Killing kernel if the map
\[
 K\longmapsto T_1(K;h):=\tfrac12P_b C_b\Lie_Kh,\qquad K\in\mathfrak k_b,
\]
 is injective. For a smooth affine metric path, analytic perturbation theory for elliptic self-adjoint operators (after identifying the varying $L^2$ products; see \cite{Kato}) gives small eigenvalue branches $\lambda_a(\varepsilon)=\varepsilon^2\mu_a+O(\varepsilon^3)$ with $\mu_a>0$ in this case. Here the leading matrix is the Gram matrix of $T_1(K_a;h)$ in an orthonormal basis of Killing fields; equivalently, it is the second-order Schur complement of $A_{g_\varepsilon}$ after removal of the spectrally separated block. To verify the identification directly, choose differentiable normalized eigenforms $\eta_a(\varepsilon)$ with $\eta_a(0)=K_a^{\flat_b}$. Since $\lambda_a(0)=0$ and the eigenvalues are nonnegative on both sides, $\lambda_a'(0)=0$. Differentiation of the eigenvalue equation shows that the coefficient of $\varepsilon$ in $B_{g_\varepsilon}^*\eta_a(\varepsilon)$ lies in $\ker B_b$. It is also orthogonal to $b$ because $B_g^*\eta$ is orthogonal to $g$ for all metrics. Writing $Y_a(\varepsilon)=\eta_a(\varepsilon)^{\sharp_{g_\varepsilon}}$, differentiation gives
\[
 B_{g_\varepsilon}^*\eta_a(\varepsilon)=\varepsilon\left(\tfrac12C_b\Lie_{K_a}h+B_b^*\dot Y_a^{\flat_b}\right)+O(\varepsilon^2)
 =\varepsilon T_1(K_a;h)+O(\varepsilon^2).
\]
 The second equality uses projection onto $V_b$. The identity
\[
 \ip{A_g\eta_a}{\eta_c}_{L^2(g)}=\ip{B_g^*\eta_a}{B_g^*\eta_c}_{L^2(g)}
\]
 identifies the Gram matrix and its eigenvalues. By Lemma~\ref{selfadjoint},
\begin{equation}\label{cancelcoeff}
 \ip{\Ric_{g_\varepsilon}^0}{B_{g_\varepsilon}^*\eta_a(\varepsilon)}_{L^2(g_\varepsilon)}
 =\varepsilon^2\ip{J_bh}{T_1(K_a;h)}_{L^2(b)}+O(\varepsilon^3)=O(\varepsilon^3).
\end{equation}
 Thus the contribution of the small eigenvalue to the potential is $O(\varepsilon)$ and its contribution to the projected tensor is $O(\varepsilon^2)$, despite an inverse of size $O(\varepsilon^{-2})$. In a fixed smooth nondegenerate direction the expansion \eqref{dir} therefore also holds without the divergence-free condition. One must not infer the order of the potential from the norm of the inverse alone.

\begin{remark}\label{strongissue}
 Equations \eqref{rem} and \eqref{dir} have different uniformity properties. They do not prove a two-point Lipschitz estimate, or $C^1$ regularity of $\T:H^m\to H^{m-2}$ in a full neighborhood of a symmetric metric. The normalized elements of $U_g$ can have large higher Sobolev norms even though their $L^2$ norms are one. This is the issue in transferring smooth nonlinear parabolic theory to the actual projection across symmetry strata. The results above do establish cancellation of its first-order singular term, and a uniform, two-derivative $L^2$ remainder on the fixed slice.
\end{remark}

\section{Spectral and nonlinear stability of space forms}\label{sec:stability}
\subsection{The complete space-form linearization}
Let $b=\bar g$ be a closed three-dimensional space form of sectional curvature $\kappa_0$, so $\Ric_b=2\kappa_0b$ and $s_b=6\kappa_0$. Consider the regularized DeTurck operator $\widetilde Q(g;b)$ defined by \eqref{regA}--\eqref{Qsmooth}. Its linearization at $b$ will be denoted by $\mathcal A_b$. Since $\Ric_b^0=0$ and $ds_b=0$, the derivative of the inverse in \eqref{regA} contributes zero. The right-hand side of the linearized elliptic equation is exact, hence orthogonal to the Killing kernel at $b$. Consequently the regularized linearization is
\begin{equation}\label{lin}
 \mathcal A_bh=-2P_bJ_bh-\Lie_{(B_bh)^\sharp}b.
\end{equation}
This is the actual linearization of the original DeTurck equation whenever its smoothness has been established, and otherwise is its natural formal linearization. This distinction is maintained throughout.

The full curvature-dependent formula for \eqref{lin} is
\begin{equation}\label{linfull}
 \begin{split}
 \mathcal A_bh&=-\Delta_Lh+4\kappa_0h+\tfrac23Ds_b(h)b+2B_b^*d\psi,\\
 \left(-\tfrac34\Delta-2\kappa_0\right)\psi&=-\tfrac16\big(Ds_b(h)-\overline{Ds_b(h)}\big),\qquad \int_M\psi\,dv_b=0.
 \end{split}
\end{equation}
Here the overline is the average with respect to the fixed $b$. Indeed, the Ricci variation in the DeTurck gauge is $-2D\Ric_b(h)+D(\Lie_Wg)_b(h)=-\Delta_Lh$, while the trace correction $2s_gg/3$ contributes $4\kappa_0 h+2Ds_b(h)b/3$. Formula \eqref{Aform} on a space form gives
\begin{equation}\label{Aspace}
 A_b=\tfrac12(\Delta_H-4\kappa_0)+\tfrac14d\delta_b,
\end{equation}
which yields the scalar potential equation in \eqref{linfull}. Its operator is invertible on mean-zero functions by the Lichnerowicz estimate in positive curvature and by nonpositivity of $\kappa_0$ in the other cases. Notice that \eqref{linfull} gives $\mathcal A_bb=0$, as it must for a constant scaling. In terms of the rough Laplacian, $-\Delta_Lh+4\kappa_0h=\Delta h-2\kappa_0h+2\kappa_0(\tr_bh)b$.

For the spectrum it is convenient to use the decomposition of traceless tensors described in \cite[Section~6.1]{Delay}:
\begin{equation}\label{York}
 C^\infty(S^2_0T^*M)=\TT_b\oplus_{L^2}(\delta_b^*\ker\delta_b)^0\oplus_{L^2}(\nabla^2 C^\infty(M))^0.
\end{equation}
One then adds the pure-trace summand. Here $\TT_b=\{h:\tr_bh=0,\ \delta_bh=0\}$. To justify the orthogonality in \eqref{York}, the adjoint of the trace-free Killing operator on traceless tensors is $\delta_b$. Its symbol is injective, so the image is closed in the appropriate Sobolev realizations and its complement is $\TT_b$. The Hodge splitting of $1$-forms into exact and coclosed parts gives the last two sectors; their orthogonality follows from \eqref{Aspace} or the divergence formula for the trace-free Killing operator on Einstein metrics. The Lichnerowicz commutators
\begin{equation}\label{comm}
 \delta_b\Delta_L=\Delta_H\delta_b,\qquad \Delta_L\delta_b^*=\delta_b^*\Delta_H
\end{equation}
ensure the invariance of the first two sectors. The final two sectors (trace-free Hessians and pure traces) together form scalar blocks. We use the equivalent, nonorthogonal bases consisting of a Hessian and a pure trace, which diagonalize the diffeomorphism part from the outset.

\begin{theorem}\label{spectrum}
 The spectrum of $\mathcal A_b$, realized in $H^{m-2}$ with domain $H^m$, is described as follows.
 \begin{enumerate}
 \item On $\TT_b$, $\mathcal A_b=\Delta-2\kappa_0 I$. Its quadratic form satisfies
 \begin{equation}\label{TTbound}
 \ip{\mathcal A_bh}{h}_{L^2(b)}\leq
 \begin{cases}
 -2\kappa_0\|h\|_{L^2}^2,&\kappa_0>0,\\
 0,&\kappa_0=0,\\
 \kappa_0\|h\|_{L^2}^2,&\kappa_0<0.
 \end{cases}
 \end{equation}
 In the flat case its kernel consists of parallel TT-tensors.
 \item For each coclosed $1$-form $\theta$ with $\Delta_H\theta=\lambda\theta$ and $\delta_b^*\theta\ne0$, the associated tensor $\delta_b^*\theta$ has eigenvalue $4\kappa_0-\lambda<0$.
 \item If $-\Delta u=\nu u$ with $\nu>0$ and the scalar block is two-dimensional, the block spanned by $\nabla^2u$ and $ub$ is invariant and its two eigenvalues are
 \begin{equation}\label{scalarspec}
 \mu_1(\nu)=4\kappa_0-\nu,\qquad
 \mu_2(\nu)=-\frac{\nu(\nu-4\kappa_0)}{9\nu-24\kappa_0}.
 \end{equation}
 The block is one-dimensional precisely in the exceptional case $\nu=3\kappa_0>0$ on the round sphere, when $\nabla^2u=-\kappa_0ub$ and the eigenvalue is $+\kappa_0$.
 \item Constant multiples of $b$ are zero modes. There are no further spectral values besides those furnished by the preceding sectors.
 \end{enumerate}
\end{theorem}
\begin{proof}
 For TT-tensors $Ds_b(h)=0$ and $B_bh=0$. Since $\Riem_bh=-\kappa_0h$, \eqref{linfull} gives $\mathcal A_bh=\Delta h-2\kappa_0h$. For $\kappa_0<0$ we use the integrated Codazzi identity
 \begin{equation}\label{Codazzi}
 \tfrac12\int_M|\nabla_i h_{jk}-\nabla_jh_{ik}|^2\,dv_b
 =\int_M|\nabla h|^2\,dv_b+3\kappa_0\int_M|h|^2\,dv_b.
 \end{equation}
 It follows by expanding the square and integrating the mixed term by parts; commuting derivatives of a divergence-free traceless tensor on a space form gives $\int_M\nabla_i h_{jk}\nabla^j h^{ik}\,dv_b=-3\kappa_0\int_M|h|^2\,dv_b$. Thus $\|\nabla h\|_{L^2}^2\geq3|\kappa_0|\|h\|_{L^2}^2$ for negative curvature. The other cases and the flat kernel follow directly by integration by parts. This proves \eqref{TTbound}.

 In a pure diffeomorphism direction $\Lie_Yb$, $J_b(\Lie_Yb)=0$ by naturality. The DeTurck term therefore gives
 \begin{equation}\label{gaugespec}
 \mathcal A_b(\Lie_Yb)=\Lie_{(\Delta Y+2\kappa_0Y)}b.
 \end{equation}
 Equivalently, on the dual $1$-form it is the operator $-\Delta_H+4\kappa_0$. For coclosed $\theta$, $\delta_b^*\theta$ is traceless, and
 \[
 \ip{(\Delta_H-4\kappa_0)\theta}{\theta}_{L^2(b)}=2\|\delta_b^*\theta\|_{L^2(b)}^2.
 \]
 Thus every nonzero tensor in this sector has a strictly negative eigenvalue. Killing forms, including harmonic parallel forms in the flat case, yield the zero tensor rather than additional tensor modes.

 For the scalar block, use $\nabla^2u=\tfrac12\Lie_{\nabla u}b$, which gives $\mathcal A_b(\nabla^2u)=(4\kappa_0-\nu)\nabla^2u$ by \eqref{gaugespec}. For $h=ub$ the scalar variation is $2(\nu-3\kappa_0)u$ and the potential is $\psi=-4(\nu-3\kappa_0)u/(9\nu-24\kappa_0)$. Substitution in \eqref{linfull} yields
 \begin{equation}\label{matrixcalc}
 \mathcal A_b(ub)=-\frac{8(\nu-3\kappa_0)}{9\nu-24\kappa_0}\nabla^2u
 -\frac{\nu(\nu-4\kappa_0)}{9\nu-24\kappa_0}ub.
 \end{equation}
 In the indicated basis the matrix is triangular:
 \[
 \begin{pmatrix}
 4\kappa_0-\nu & -8(\nu-3\kappa_0)/(9\nu-24\kappa_0)\\
 0 & -\nu(\nu-4\kappa_0)/(9\nu-24\kappa_0)
 \end{pmatrix}.
 \]
 If the Hessian is a multiple of $ub$, taking the trace gives $\nabla^2u=-(\nu/3)ub$. The divergence identity for a Hessian then implies $\nu=3\kappa_0$, and Obata's theorem \cite{Obata} identifies the round sphere in this case. Direct substitution yields $\mathcal A_b(ub)=\kappa_0ub$; the degenerate block must not be assigned a second eigenvalue. Finally, the commutators \eqref{comm} and the decomposition \eqref{York}, refined by the eigenbases of the Hodge and scalar Laplacians, give a complete set of invariant finite-dimensional eigenspaces or blocks, together with the TT eigenspaces of the elliptic Lichnerowicz operator. These decompositions are complete in $L^2$ and in the associated Sobolev scales by elliptic regularity. Since $\mathcal A_b$ has compact resolvent, any spectral value is an eigenvalue, and its eigenvector must have a nonzero component in one of these blocks. This proves completeness of the description.
\end{proof}

\begin{corollary}\label{spectralgap}
 For $\kappa_0<0$, the kernel is $\mathbb Rb$ and on its complementary spectral space the spectrum satisfies $\operatorname{Re}\mu\leq-\gamma_b$, with
 \[
 \gamma_b=\min\{|\kappa_0|,\nu_1/9\}>0,
 \]
 where $\nu_1$ is the first nonzero scalar Laplacian eigenvalue. If $\kappa_0=0$, the kernel consists exactly of parallel symmetric tensors, and the remaining spectrum is strictly negative and separated from zero. If $\kappa_0>0$, all nonconstant tensor modes are strictly negative except for the first scalar harmonics on the round sphere itself, which have eigenvalue $+\kappa_0$ and correspond to pure diffeomorphism directions. On the round sphere this exceptional eigenspace has dimension four.
\end{corollary}
\begin{proof}
 The first assertion follows from \eqref{TTbound}, \eqref{gaugespec} and $\mu_2(\nu)\leq-\nu/9$ when $\kappa_0<0$. In the flat case \eqref{scalarspec} gives $-\nu$ and $-\nu/9$. The other nonzero modes are negative by Theorem~\ref{spectrum}; compactness of the resolvent and the explicit spectral families yield a gap. For a closed spherical space form the scalar spectrum is a subset of the spectrum $\nu_l=l(l+2)\kappa_0$ on its round universal cover. The first harmonics are restrictions of linear functions on $\mathbb R^4$. On a nontrivial free spherical quotient there is no nonzero invariant such function, since its representing vector would yield a fixed point of every deck transformation. All higher modes have $\nu\geq8\kappa_0$; for them $\mu_1(\nu)\leq-4\kappa_0$ and $\mu_2(\nu)\leq-2\kappa_0/3$. The round sphere's first harmonics are conformal pure diffeomorphism directions by the Hessian identity. The spectral families are discrete and diverge to the stable side except for the listed finite-dimensional modes.
\end{proof}

\subsection{Relation to conformally covariant operators}
We record a connection between the TT part of our operator and the operators studied by Delay \cite{Delay}. In the notation of that preprint, $\Ric_b=2(n-1)\lambda b$ and $\Lambda=\Delta_L-4(n-1)\lambda$. Thus $\lambda=\kappa_0/2$ and $\Lambda=\Delta_L-4\kappa_0$ for $n=3$. The TT part of our linearization is $-\Lambda$. The factorization in \cite[Proposition~6.3]{Delay}, for $n=3$ and order $2$, reads
\begin{equation}\label{U1}
 2U_1=\Lambda+\tfrac34\kappa_0 I\quad\text{on }\TT_b.
\end{equation}
Consequently $\mathcal A_b|_{\TT_b}=-2U_1+\tfrac34\kappa_0 I$. This identity only concerns the TT sector; in the other sectors the harmonic projection yields its own nonlocal spectral multipliers.

For the unit round sphere, let $h_l$ denote a TT spherical harmonic of degree $l\geq2$. Then $\nabla^*\nabla h_l=(l(l+2)-2)h_l$ and $\Lambda h_l=l(l+2)h_l$. The critical scattering operator $\mathcal S$ of the hyperbolic ball in \cite[Proposition~10.6]{Delay} has eigenvalue $l(l+1)(l+2)/3$ on $h_l$. It follows by spectral calculus on TT-tensors that
\begin{equation}\label{scatter}
 \mathcal S=\tfrac13\Lambda(\Lambda+I)^{1/2},\qquad \mathcal A_b|_{\TT_b}=-\Lambda.
\end{equation}
The Hessian of renormalized volume at the hyperbolic ball satisfies, on TT-tensors,
\[
 D^2V(h,h)=-\tfrac14\ip{\mathcal Sh}{h}_{L^2}
 =-\tfrac1{12}\ip{\Lambda(\Lambda+I)^{1/2}h}{h}_{L^2}.
\]
Thus positivity of the same operator $\Lambda$ underlies the TT stability of our flow and the negative second variation of renormalized volume. The latter is conformally invariant and does not control the scalar curvature modes of \eqref{HTRF}; our proof of stability treats those modes separately. The extension problem for Killing fields in \cite[Section~11]{Delay} concerns Poincar\'e--Einstein fillings, whereas the rank-changing projection considered in Section~\ref{subsec:rank} is an intrinsic problem on the evolving closed manifold.

\subsection{Normal stability of the original flow in regular elliptic classes}
We now apply the abstract result of Pr\"uss, Simonett and Zacher \cite[Theorem~3.1 and Example~3]{PSZ}. In the sign convention $u_t=Q(u)$, its assumptions require that the nonlinear map $Q:E_1\to E_0$ be sufficiently smooth and locally well-posed in a maximal-regularity setting; the equilibria near a fixed equilibrium form a finite-dimensional $C^1$ manifold; its tangent space is the kernel of $DQ$; zero is semisimple; and the remaining spectrum lies strictly in the left half-plane. It yields global existence and exponential convergence to an equilibrium for initial data sufficiently close in the trace space, which is $E_1$ in the time-H\"older setting of Section~\ref{sec:local}.

\begin{theorem}\label{stability}
 Let $(M^3,b)$ be a closed space form of sectional curvature $\kappa_0$ and $G$ a compact subgroup of its isometries. Assume
 \begin{equation}\label{Ghyp}
 (\ker B_b^*)^G=\{0\},
 \end{equation}
 and, in positive curvature, assume additionally
 \begin{equation}\label{Ghyp2}
 \{u:-\Delta_bu=3\kappa_0u\}^G=\{0\}.
 \end{equation}
 For every integer $m\geq6$ there is $\varepsilon>0$ such that each smooth $G$-invariant metric $g_0$ satisfying
 \begin{equation}\label{small}
 \Vol_{g_0}=\Vol_b,\qquad \|g_0-b\|_{H^m(b)}<\varepsilon
 \end{equation}
 yields a global smooth solution of \eqref{HTRF}, unique among smooth $G$-invariant solutions. It converges exponentially in every $C^r$ norm to a metric of sectional curvature $\kappa_0$. If $\kappa_0\ne0$ its limit is $\varphi_\infty^*b$ for a diffeomorphism $\varphi_\infty$. If $\kappa_0=0$ its limit is $\varphi_\infty^*b_*$, where $b_*$ is a positive definite $G$-invariant tensor parallel for $b$ and has the prescribed volume. For $\kappa_0<0$ no restriction of symmetry on $g_0$ is needed.
\end{theorem}
\begin{proof}
 Work in the Banach pair $(E_0^G,E_1^G)$ defined in Section~\ref{sec:local}, on the open set of positive definite invariant tensors near $b$. By Lemma~\ref{symlemma}, the smooth regularized equation agrees with the original DeTurck equation on this set. Equations \eqref{Qsmooth}, \eqref{resolvent} and the subsequent maximal-regularity discussion establish the analytic assumptions of \cite{PSZ}. The spectrum of the restricted operator is described by the invariant parts of the sectors in Theorem~\ref{spectrum}; group averaging commutes with the linearized operator and the decompositions. Hypothesis \eqref{Ghyp2} removes the exceptional positive modes, and Corollary~\ref{spectralgap} gives the required spectral gap.

 We verify the kernel and equilibrium-manifold conditions without imposing the volume constraint at this stage. When $\kappa_0\ne0$ the kernel is $\mathbb Rb$. The metrics $cb$, $c>0$ close to one, are equilibria since $\Ric_{cb}^0=0$ and $W(cb,b)=0$. Differentiation of the volume preservation identity at $b$ gives $\int_M\tr_b\mathcal A_bh\,dv_b=0$. Indeed the entire regularized equation preserves volume, since $\tr_g B_g^*\widetilde\theta_g=\tfrac12\delta_g\widetilde\theta_g$ and a Lie derivative has integral trace zero. Thus $\im\mathcal A_b\cap\ker\mathcal A_b=0$. For $\kappa_0=0$ the kernel is the finite-dimensional space
 \[
 \mathcal P_b^G=\{h:\nabla_bh=0,\ \gamma^*h=h\text{ for every }\gamma\in G\}.
 \]
 The family $b+h$, $h\in\mathcal P_b^G$, $b+h>0$, consists of flat equilibria with the same Levi-Civita connection as $b$. For each parallel tensor $k$, $\ip{\mathcal A_bh}{k}_{L^2}=0$: in \eqref{linfull} all curvature terms vanish and all remaining terms contain derivatives, whose integrals against $k$ vanish. Hence in the flat case also $\im\mathcal A_b\cap\ker\mathcal A_b=0$. In both cases compact resolvent makes zero an isolated eigenvalue of finite algebraic multiplicity, and the absence of generalized eigenvectors proves semisimplicity. The range is closed and $E_0^G=\ker\mathcal A_b\oplus\im\mathcal A_b$.

 In each case the displayed equilibrium family has tangent space exactly the kernel. To see it exhausts nearby equilibria, project the stationary equation onto the spectral range of $\mathcal A_b$. The derivative on the complementary subspace of $E_1^G$ is an isomorphism onto the range in $E_0^G$. The implicit function theorem represents all solutions of this projected equation as a graph over the kernel. The equilibrium family already found is a graph over an open set in the kernel (by the finite-dimensional inverse function theorem), so it coincides locally with that graph. In particular there are no other nearby equilibria of the full equation. All conditions of the normal stability theorem are now verified.

 The solution $\widehat g(t)$ of the gauged equation exists globally in a small neighborhood and converges exponentially in $H^m$ to a member $b_*$ of the equilibrium family. Its total volume equals $\Vol_b$, by \eqref{small} and volume preservation. In the nonflat case $b_*=cb$ and $c^{3/2}=1$, so $b_*=b$. In the flat case $b_*$ is the specified parallel positive definite tensor. Lemma~\ref{smoothlemma} gives exponential convergence in every higher Sobolev norm and hence in every $C^r$ norm. For smooth initial data the solution is smooth also at time zero.

 Return to the geometric equation by solving the DeTurck ODE of Theorem~\ref{localThm}. Since $W(b_*,b)=0$, for each integer $r\geq0$,
 \[
 \|W(\widehat g(t),b)\|_{C^r}\leq C_r e^{-\gamma t}\quad(t\geq1)
 \]
 for some $\gamma>0$. Smoothness on finite time intervals and these estimates imply global existence of the diffeomorphisms $\varphi_t$ and convergence to a smooth diffeomorphism $\varphi_\infty$. In detail, the integrated $C^1$ bound gives uniform bounds on the differentials and inverse differentials by the variational equations for the ODE; higher derivative bounds follow inductively by differentiating those equations. The tail integrals of the vector field bounds then give exponential convergence of the maps and their inverses in each $C^r$. Therefore $g(t)=\varphi_t^*\widehat g(t)$ converges as claimed. Uniqueness within the invariant class follows by the harmonic map heat flow argument in Theorem~\ref{localThm}, locally at each time where two solutions agree. Equivariance ensures $G$-invariance of the constructed solution. Finally, for negative curvature the Bochner identity for a Killing field gives $\int_M|\nabla K|^2\,dv_b=\int_M\Ric_b(K,K)\,dv_b$, so $K=0$. We may take the trivial group $G$ in that case.
\end{proof}

\begin{corollary}[Hyperbolic stability]\label{hypcor}
 Every closed three-dimensional hyperbolic metric of fixed sectional curvature is dynamically stable for \eqref{HTRF} under all sufficiently small smooth perturbations of the same volume, in the sense of Theorem~\ref{stability}.
\end{corollary}
\begin{corollary}[Spherical stability in an invariant class]\label{spherecor}
 On the round $S^3\subset\mathbb R^4$ let $G$ be the group of the sixteen independent coordinate sign changes. All sufficiently small smooth $G$-invariant perturbations of the round metric of fixed volume converge exponentially under \eqref{HTRF} to a round metric pulled back by a diffeomorphism.
\end{corollary}
\begin{proof}
 Every round Killing field has the form $K(x)=Ax$ for a skew-symmetric $4\times4$ matrix $A$. Invariance under all sign changes forces $A$ to commute with each diagonal sign matrix, hence to be diagonal and therefore zero. This proves \eqref{Ghyp}. First harmonics are linear functions on $\mathbb R^4$ restricted to the sphere, and no nonzero linear function is invariant under all sign changes. This proves \eqref{Ghyp2}. Apply Theorem~\ref{stability}. The class is infinite-dimensional: for instance, it contains the normalized conformal metrics $c_\epsilon e^{2\epsilon(x_1^2-x_2^2)}b$ with $c_\epsilon$ chosen to keep the volume fixed.
\end{proof}
\begin{corollary}[Flat normal stability in an invariant class]\label{flatcor}
 On a rectangular flat three-torus let $G$ consist of independent coordinate reflections. Then small smooth $G$-invariant perturbations converge exponentially under \eqref{HTRF} to pullbacks of parallel flat metrics. The fixed-volume family of limiting parallel metrics is two-dimensional.
\end{corollary}
\begin{proof}
 The Killing fields of a flat torus are parallel, and none of its nonzero constant vector fields is invariant under all coordinate reflections. The invariant parallel symmetric tensors are precisely the diagonal constant tensors in these coordinates. Their positive definite metrics form a three-dimensional family, with one independent volume constraint. Apply Theorem~\ref{stability}.
\end{proof}

\subsection{The moving DeTurck gauge on the round sphere}\label{subsec:moving}
The first scalar harmonics on the round sphere have positive eigenvalue $\kappa_0$ for the fixed-background DeTurck linearization. This is a gauge effect: the corresponding tensors are tangent to a family of round metrics, all stationary for the geometric flow. We describe an autonomous modification that turns these modes into center directions without changing the principal symbol.

Let $b$ be a round metric on $S^3$ of curvature $\kappa_0>0$ and volume $V_0$. Consider the local conformal orbit
\begin{equation}\label{conforbit}
 \mathcal M=\{\psi^*b:\psi\in\operatorname{Conf}_0(S^3)\}\quad\text{near }b.
\end{equation}
This is a smooth four-dimensional manifold, locally parametrized by the homogeneous space of the conformal group modulo isometries. Its tangent space at $b$ is
\[
 \mathcal K=\{ub:-\Delta_bu=3\kappa_0u\}.
\]
To see this directly, gradients of the first eigenfunctions have Lie derivatives $-2\kappa_0ub$; the conformal Killing algebra on the round $3$-sphere has dimension ten, of which six dimensions generate isometries. All metrics in $\mathcal M$ have volume $V_0$. They are not, however, all equilibria for the fixed-background DeTurck equation. For a conformal change $g=e^{2u}b$ in dimension three,
\[
 W(g,b)=-e^{-2u}\nabla_bu,
\]
which need not vanish even if $g$ is round.

For metrics of volume $V_0$ near $b$ choose $\beta_0(g)\in\mathcal M$ by the orthogonality conditions
\begin{equation}\label{orthbeta}
 g-\beta_0(g)\perp_{L^2(\beta_0(g))}T_{\beta_0(g)}\mathcal M.
\end{equation}
In local coordinates on $\mathcal M$, the derivative of these four equations with respect to the four orbit parameters at $b$ is the negative Gram matrix of a basis of $\mathcal K$, hence is invertible. This gives a unique smooth local choice of the metric $\beta_0(g)$ by the implicit function theorem; no choice of representative of the diffeomorphism modulo isometries is needed. Extend it to an open set of all nearby metrics by setting
\begin{equation}\label{betaext}
 c(g)=(\Vol_g/V_0)^{2/3},\qquad \beta(g)=c(g)\beta_0(c(g)^{-1}g).
\end{equation}
In particular $\beta(b)=b$ and $D\beta_b$ is the $L^2(b)$ orthogonal projection onto $\mathbb Rb\oplus\mathcal K$. The volume condition implies $c(g)^{-1}g$ has volume $V_0$. The construction is equivariant under isometries of $b$.

Define the regularized moving-gauge equation
\begin{equation}\label{movingeq}
 \partial_tg=\widetilde Q_{\rm mov}(g):=-2\widetilde\T_b(g)+\Lie_{W(g,\beta(g))}g,
\end{equation}
with the fixed elliptic regularization \eqref{regA}. A finite-dimensional parameter map such as $\beta$ is smooth as a map into every spatial Sobolev space. Thus the new equation is a smooth fully nonlinear map $E_1\to E_0$. Every metric $c\psi^*b$ sufficiently close to $b$ is an equilibrium: its traceless Ricci tensor and scalar curvature differential vanish, and $\beta(c\psi^*b)=c\psi^*b$.

\begin{proposition}\label{movspec}
 The linearization of \eqref{movingeq} at $b$ is
 \begin{equation}\label{movlin}
 \mathcal A_{\rm mov}=\mathcal A_b-\kappa_0\Pi_{\mathcal K},
 \end{equation}
 where $\Pi_{\mathcal K}$ is the fixed $L^2(b)$ projection onto $\mathcal K$. It has the same normally elliptic principal symbol as \eqref{fullsymbol}. Its kernel is $\mathbb Rb\oplus\mathcal K$, zero is semisimple, and the remaining spectrum is bounded away from zero in the left half-plane.
\end{proposition}
\begin{proof}
 Differentiate the identity $W(g,g)=0$ at $b$. The two partial derivatives of $W$ at $(b,b)$ are opposite, and the first is $-(B_bh)^\sharp$. Thus the linearized moving gauge adds $\Lie_{(B_bD\beta_bh)^\sharp}b$ to \eqref{lin}. The scale direction has zero Bianchi operator. For $k=ub\in\mathcal K$ one has $B_bk=du/2$ and $\Lie_{(B_bk)^\sharp}b=\nabla^2u=-\kappa_0k$, which proves \eqref{movlin}. The correction is finite rank and smoothing, so it does not change the principal symbol. The decomposition in Theorem~\ref{spectrum} shows that $\mathcal K$ and its orthogonal complement are invariant: the other scalar modes are orthogonal to the first harmonics and TT and coclosed sectors are orthogonal to pure traces. Hence the four positive eigenvalues are changed to zero, with no other changes. The scale direction is an isolated one-dimensional block, and the higher scalar, TT, and coclosed blocks have spectra bounded away from zero. Thus zero is semisimple and the remaining spectral assertion follows from Corollary~\ref{spectralgap}.
\end{proof}

\begin{theorem}\label{movstability}
 The regularized moving-gauge equation \eqref{movingeq} has, for all sufficiently small smooth $H^m$ perturbations of a round metric $b$ ($m\geq6$), a unique global smooth solution converging exponentially in every $C^r$ norm to an equilibrium of the form $c\psi^*b$. If the initial volume equals $V_0$, then $c=1$. No symmetry restriction is imposed for this regularized equation.
\end{theorem}
\begin{proof}
 The analytic assumptions of the normal stability theorem hold by smoothness of \eqref{regA}, \eqref{betaext}, normal ellipticity, and the time-H\"older maximal-regularity framework of Section~\ref{sec:local}. The moving background contributes only a smoothing finite-rank term to the linearization at $b$. Proposition~\ref{movspec} identifies the kernel and proves semisimplicity and the spectral gap. The family of equilibria $c\psi^*b$ is a smooth five-dimensional local manifold tangent to the kernel. As in the proof of Theorem~\ref{stability}, the range equation and the implicit function theorem show that it exhausts the nearby equilibria. The abstract normal stability theorem gives global existence and exponential convergence in $H^m$. Lemma~\ref{smoothlemma} gives smooth convergence and regularity for smooth initial data. The regularized equation preserves volume, since $\tr_g\widetilde\T_b(g)=-\delta_g\widetilde\theta_g/2$ has integral zero, and the integral trace of the Lie derivative is zero. Consequently $c=1$ for equal initial volume.
\end{proof}

Theorem~\ref{movstability} concerns the regularized equation, not the original harmonic traceless Ricci flow on unrestricted perturbations. On the invariant class of Lemma~\ref{symlemma} the two projected curvature tensors coincide. In that case the moving gauge can also be undone by the DeTurck ODE, and the same stability argument applies to the geometric flow. In general, undoing the gauge does not remove the fixed finite-dimensional regularization: it changes the reference data of that regularization under pullback. This is why Theorem~\ref{stability} and Theorem~\ref{movstability} have different hypotheses.

\subsection{Quadratic drift along the conformal orbit}
There is a useful estimate for the actual projection independent of the regularization. It quantifies the motion of the finite-dimensional background even in the presence of emerging Killing fields.
\begin{proposition}\label{drift}
 Let $g(t)$ be any smooth solution of \eqref{HTRF} of volume $V_0$ remaining sufficiently close to the round metric. Write $b(t)=\beta_0(g(t))$ and $v(t)=g(t)-b(t)$. For every integer $r\geq0$,
 \begin{equation}\label{driftineq}
 \|\partial_tb(t)\|_{C^r}\leq C_r\|v(t)\|_{C^1}\|v(t)\|_{H^2}.
 \end{equation}
 This conclusion is independent of the dimension of $\ker B_{g(t)}^*$.
\end{proposition}
\begin{proof}
 Denote $b(t)$ at a fixed time by $b'$. For every first spherical harmonic $u$ of $b'$, the Hessian identity gives $B_{b'}^*du=\kappa_0ub'/2$. Thus the tangent tensors to $\mathcal M$ at $b'$ are in $\im B_{b'}^*$. On the other hand, $B_g\T(g)=0$ gives $\ip{\T(g)}{B_g^*du}_{L^2(g)}=0$. The difference of the two adjoints and the two products is bounded by $C\|g-b'\|_{C^1}$, with constants uniform on a small compact coordinate neighborhood of the orbit. Also $\|\T(g)\|_{L^2(g)}\leq\|\Ric_g^0\|_{L^2(g)}\leq C\|g-b'\|_{H^2}$. Consequently
 \[
 |\ip{\T(g)}{ub'}_{L^2(b')}|\leq C\|v\|_{C^1}\|v\|_{H^2}
 \]
 for a uniformly normalized basis of tangent tensors. Differentiate \eqref{orthbeta}. In local orbit coordinates the linear system for the coordinate velocities has coefficient matrix equal to the Gram matrix plus a term of order $\|v\|_{L^2}$. Its inverse is uniformly bounded in the chosen neighborhood. Since $g_t=-2\T(g)$, the right-hand side has the asserted order. Every $C^r$ norm of the tangent tensors is uniformly controlled on this finite-dimensional coordinate neighborhood, giving \eqref{driftineq}.
\end{proof}

\subsection{Consequences and the remaining rank-changing regime}
Theorem~\ref{stability} provides a dynamical realization of harmonic critical metrics near space forms in the stated classes. Corollary~\ref{hypcor} imposes no symmetry restriction, whereas Corollaries~\ref{spherecor} and \ref{flatcor} exhibit infinite-dimensional classes of perturbations with a uniform elliptic constraint. On the round sphere the nongeometric unstable modes can be removed entirely by the moving gauge, and Theorem~\ref{movstability} provides an unrestricted smooth regularized evolution.

The distinction at symmetric metrics is captured quantitatively by Theorem~\ref{remainder}. In particular, if $\delta_bh=0$, the actual projected curvature has the linear term $P_bJ_bh$ and the uniform remainder of order $\|h\|_{C^1}\|h\|_{H^2}$. This estimate is stronger than pointwise directional differentiability and needs no uniform spectral gap of $A_g$ on the full complement of its changing kernel. The small-eigenvalue cancellation \eqref{cancelcoeff} shows explicitly why a potential singularity of the inverse need not be a singularity of the projected curvature at first order.

To extend the nonlinear parabolic theorem directly to arbitrary small perturbations of the round metric for \eqref{HTRF}, one still needs either an appropriate strong-norm regularity estimate for $\T(g)$ across symmetry strata or an existence and stability method which only uses low-norm estimates such as \eqref{rem}. The latter inequality alone does not imply the two-point estimates required by the smooth fully nonlinear theory, and normal ellipticity of a formal symbol alone cannot supply those estimates. A direct approach based on the dissipative part of \eqref{Lprime} is another natural problem. The cancellation mechanism and the moving-gauge construction isolate the two distinct issues of varying Killing kernels and conformal gauge modes.

Finally, the local stability results require the existence of a reference space form. They are therefore geometric stability statements rather than an existence theorem for a constant-curvature metric on an arbitrary closed three-manifold. In conjunction with independent curvature pinching criteria they suggest further questions about larger basins of convergence for \eqref{HTRF}.

\section{Integral pinching and homogeneous solutions}\label{sec:pinching}
The preceding stability results start with a reference space form. Here we complement them by a quantitative variational criterion for the existence of a stationary metric and by global solutions of the original equation in a homogeneous family. We also obtain a precise obstruction to the unconditional monotonicity of the curvature-square energy. The variational criterion and the initial Berger metrics arise from \cite{PinchingNote}; the velocity formulation, dynamical reduction and energy evolution below develop these observations within the projected flow.

\subsection{Variational existence criteria and integral curvature pinching}
The integral pinching theorem of Catino and Djadli \cite[Theorem~1.3]{CatinoDjadli} asserts that a closed three-manifold with $s_g>0$ and
\begin{equation}\label{CD}
 \int_M|\Ric_g|^2\ddv\leq\frac38\int_M s_g^2\ddv
\end{equation}
admits a conformal metric of positive Ricci curvature. Hamilton's theorem \cite{Hamilton} then yields a metric of constant positive sectional curvature. The decomposition $|\Ric_g|^2=|\Ric_g^0|^2+s_g^2/3$ converts \eqref{CD} into
\begin{equation}\label{CDtf}
 \int_M|\Ric_g^0|^2\ddv\leq\frac1{24}\int_Ms_g^2\ddv.
\end{equation}
The constant $1/24$ is the difference $3/8-1/3$. In particular the nonstrict inequality is allowed by the cited theorem.

\begin{theorem}[Existence criterion in terms of the initial velocity]\label{thm:pinching}
 Let $M^3$ be closed and connected, and let $g_0$ have constant positive scalar curvature. Suppose one of the following equivalent inequalities holds:
 \begin{align}
  \mathcal N(g_0)^2&\leq\tfrac1{24}s_{g_0}^2\Vol_{g_0},\label{pinch-defect}\\
  \|\T(g_0)\|_{L^2(g_0)}^2&\leq\tfrac1{24}s_{g_0}^2\Vol_{g_0},\label{pinch-T}\\
  \|-2\T(g_0)\|_{L^2(g_0)}^2&\leq\tfrac16s_{g_0}^2\Vol_{g_0}.\label{pinch-velocity}
 \end{align}
 Then $M$ admits a stationary metric $g_*$ for \eqref{HTRF} of constant positive sectional curvature, with $\Vol_{g_*}=\Vol_{g_0}$. This metric is harmonically critical for $S$. If $M$ is simply connected, then it is diffeomorphic to $\mathbb S^3$.
\end{theorem}
\begin{proof}
 The equivalences follow from \eqref{defect-speed}. Each inequality is equivalent to \eqref{CDtf} at $g_0$. Apply the Catino--Djadli and Hamilton theorems recalled above, and rescale the resulting space form by a positive constant to prescribe its volume. Theorem~\ref{stationary} and Proposition~\ref{prop:var-rigidity} identify its two criticality properties. The simply connected conclusion follows from the classification of complete simply connected constant-curvature manifolds.
\end{proof}

\begin{corollary}[Yamabe formulation]\label{cor:yamabe}
 Suppose a conformal class on $M^3$ has positive Yamabe constant $Y(M,[g])$ and contains a unit-volume Yamabe metric $g_Y$ with
 \[
 \mathcal N(g_Y)^2\leq \frac{Y(M,[g])^2}{24}.
 \]
 Then the conclusions of Theorem~\ref{thm:pinching} hold.
\end{corollary}
\begin{proof}
 The normalized Yamabe metric has constant scalar curvature $s_{g_Y}=Y(M,[g])>0$ (see \cite{Aubin}); apply \eqref{pinch-defect}.
\end{proof}
The criterion \eqref{pinch-defect} is scale invariant as a comparison of the two quantities: under $g\mapsto c^2g$ both sides scale by $c^{-1}$. On an arbitrary positive-scalar-curvature metric the existence criterion \eqref{CDtf} still applies; the constant-scalar-curvature assumption gives the exact equivalence with \eqref{pinch-velocity}. Theorem~\ref{thm:pinching} concerns the existence of an equilibrium. The deformation in its proof uses the established conformal deformation theorem and Hamilton's Ricci flow, not a convergence assertion for \eqref{HTRF} from the original pinched metric.

\begin{remark}[Yamabe representatives and toric collars]\label{rem:toric-collar}
The solution of the Yamabe problem, completed by Schoen (see \cite{LeeParker}), supplies a constant-scalar-curvature metric in each conformal class. The sign of its scalar curvature is the sign of the Yamabe constant of that class. Corollary~\ref{cor:yamabe} thus requires a positive Yamabe class and a Yamabe representative satisfying the pinching condition.

In dimension three, write $\mathsf{Sch}_g=\Ric_g-\tfrac14s_g g$ for the Schouten tensor. Let $\sigma_2(\mathsf{Sch}_g)$ denote the sum of the three pairwise products of the eigenvalues of $g^{-1}\mathsf{Sch}_g$. Then
\[
 \int_M \sigma_2(\mathsf{Sch}_g)\ddv
 =\frac12\int_M\left(\frac{s_g^2}{24}-|\Ric_g^0|^2\right)\ddv .
\]
Thus \eqref{CDtf} is equivalent to nonnegativity of this integral. In a construction by Dehn filling (see \cite[\S~5.3]{GompfStipsicz}), this expression records the contribution of the transition collar to the pinching condition.

Consider a collar with flat torus sections and metric
$g=ds^2+a(s)^2(d\theta+c(s)\,d\varphi)^2+b(s)^2d\varphi^2$.
Let $s$ increase from the exterior toward the core of the filling solid torus, and set $m=-(\log(ab))'$, with primes denoting derivatives in $s$. On an interval of decreasing section area, $m>0$. The scalar curvature formula
\[
 s_g=2m'-m^2-((\log a)')^2-((\log b)')^2-\frac{a^2(c')^2}{2b^2}
\]
gives
\[
 (\log(am))'=\frac{((\log b)')^2}{m}+\frac{a^2(c')^2}{4b^2m}+\frac{s_g}{2m}.
\]
Hence $am$ is strictly increasing if $s_g>0$. If the collar is smoothly joined to the product of a spherical cap and a circle, with $\theta$ the meridian of period $2\pi$, then $am=\cos\theta_0<1$ at the joint, where $\theta_0$ is the polar angle of the cap boundary. Consequently $am<1$ is necessary already at the entrance to such a collar.
\end{remark}

\subsection{Global harmonic traceless Ricci flow on Berger spheres}\label{subsec:berger}
On a homogeneous metric the scalar curvature is spatially constant. By Theorem~\ref{different} and Corollary~\ref{homogeneous-coincidence}, the projected velocity coincides with the normalized Ricci velocity at every such metric. Consequently every homogeneous normalized Ricci trajectory is also a trajectory of \eqref{HTRF}, without any restriction on the dimension of the Killing kernel. This observation makes it possible to give a global, explicit dynamical example with no smallness condition.

Let $\omega_1,\omega_2,\omega_3$ be a left-invariant coframe on $\mathrm{SU}(2)\cong\mathbb S^3$, with dual frame satisfying $[e_i,e_j]=2e_k$ for cyclic $(i,j,k)$. The metric $\omega_1^2+\omega_2^2+\omega_3^2$ then has sectional curvature one. Here $\omega_i^2$ denotes $\omega_i\otimes\omega_i$. The two-parameter Berger family is
\begin{equation}\label{berger}
 g_{a,b}=a(\omega_1^2+\omega_2^2)+b\omega_3^2,\qquad a,b>0,
 \qquad x=\frac ba.
\end{equation}
For clarity, the orthonormal frame is $E_1=e_1/\sqrt a$, $E_2=e_2/\sqrt a$, $E_3=e_3/\sqrt b$. The bracket constants in cyclic order are $2\sqrt b/a,2/\sqrt b,2/\sqrt b$. Substituting these into the Ricci formula for a unimodular orthonormal frame, $r_i=\tfrac12(c_i^2-(c_j-c_k)^2)$ with $[E_j,E_k]=c_iE_i$ (see \cite{Milnor}), gives the Ricci eigenvalues and scalar curvature:
\begin{equation}\label{berger-ric}
 r_1=r_2=\frac{4-2x}{a},\qquad r_3=\frac{2x}{a},\qquad s=\frac{8-2x}{a}.
\end{equation}
In particular the eigenvalues of $\Ric_g^0$ are
\begin{equation}\label{berger-tf}
 r_1^0=r_2^0=\frac{4(1-x)}{3a},\qquad r_3^0=-\frac{8(1-x)}{3a}.
\end{equation}
The volume is $V(a,b)=2\pi^2a\sqrt b$. Since $s$ is constant, $B_g\Ric_g^0=0$ and $\T(g)=\Ric_g^0$. In the coframe of \eqref{berger}, the equation is therefore precisely
\begin{equation}\label{berger-ode}
 \dot a=\frac83(x-1),\qquad \dot b=\frac{16}{3}x(1-x).
\end{equation}
Differentiating $x=b/a$ and using \eqref{berger-ode} gives
\begin{equation}\label{berger-x}
 \dot x=\frac8a x(1-x).
\end{equation}
The volume condition $a^2b=a_0^2b_0$ implies, with $a_*=(a_0^2b_0)^{1/3}$,
\begin{equation}\label{berger-scale}
 a=a_*x^{-1/3},\qquad b=a_*x^{2/3},\qquad
 \dot x=\frac8{a_*}x^{4/3}(1-x).
\end{equation}

\begin{theorem}[Global Berger trajectories]\label{thm:berger}
 For every initial Berger metric $g_{a_0,b_0}$, $a_0,b_0>0$, there is a unique trajectory of \eqref{HTRF} within the Berger family, defined for all $t\geq0$. It converges smoothly and exponentially to the round metric of the same volume,
 \begin{equation}\label{berger-limit}
  g_\infty=a_*(\omega_1^2+\omega_2^2+\omega_3^2),
  \qquad a_*=(a_0^2b_0)^{1/3}.
 \end{equation}
 If $a_0\ne b_0$, the deformation parameter has the exact asymptotic rate
 \begin{equation}\label{berger-rate}
 \lim_{t\to\infty}e^{8t/a_*}(x(t)-1)=\ell,\qquad \ell\ne0.
 \end{equation}
\end{theorem}
\begin{proof}
 The scalar equation in \eqref{berger-scale} is smooth on $(0,\infty)$. Its vector field is positive for $0<x<1$ and negative for $x>1$. By uniqueness, $x(t)$ remains between $x(0)$ and $1$, in a compact interval of positive numbers. Global existence follows, and monotonicity forces the limit to be $1$. Write $y=x-1$ and $c=8/a_*$. Then $y'=-c x^{4/3}y$. Since $x$ is bounded below by $\min\{1,x(0)\}>0$, $y$ decays exponentially. In particular $\int_0^\infty|x^{4/3}-1|\,dt$ is finite, and the exact integration
 \[
 e^{ct}y(t)=y(0)\exp\left(-c\int_0^t(x(\tau)^{4/3}-1)\,d\tau\right)
 \]
 proves \eqref{berger-rate}. Equations \eqref{berger-scale} and \eqref{berger} give exponential convergence of all tensor derivatives. The round initial metric is stationary.
\end{proof}
No positivity of the initial scalar or Ricci curvature is required: \eqref{berger-ric} allows $s\leq0$ when $x\geq4$ and a negative Ricci eigenvalue when $x>2$. Such metrics are included in Theorem~\ref{thm:berger}. The assertion of uniqueness is within the homogeneous Berger family, where the equation reduces to \eqref{berger-scale}; no assertion of unrestricted local well-posedness at a metric with Killing fields is needed. The homogeneous dynamics is that of normalized Ricci flow, whose homogeneous three-dimensional theory is classical (see \cite{IJ}); the identification with the original harmonic projection equation gives its exact realization here.

\begin{proposition}[The pinched Berger interval]\label{prop:berger-pinch}
 For $g_{a,b}$ of positive scalar curvature, the condition \eqref{pinch-defect} holds if and only if
 \begin{equation}\label{berger-pinch}
 \frac47\leq x\leq\frac43.
 \end{equation}
 The interval is preserved by \eqref{berger-scale}.
\end{proposition}
\begin{proof}
 From \eqref{berger-tf} and \eqref{berger-ric},
 \[
 \frac{|\Ric_g^0|^2}{s_g^2}=
 \frac83\left(\frac{1-x}{4-x}\right)^2.
 \]
 Since $0<x<4$, the requirement that this expression be at most $1/24$ is equivalent to $8|1-x|\leq4-x$. Separating $x\leq1$ and $x\geq1$ gives \eqref{berger-pinch}. The preservation follows from monotone motion toward $1$. The endpoints are included. For the one-parameter convention $a=1$, $b=\tau^2$ of \cite{PinchingNote}, this is precisely $4/7\leq\tau^2\leq4/3$.
\end{proof}
The interval contains nonstationary initial metrics, and in this family the actual basin of global convergence is the entire positive half-line, strictly larger than the interval supplied by the existence criterion.

\subsection{Non-monotonicity of the traceless Ricci energy}\label{subsec:nonmonotone}
The integral identities of Section~\ref{sec:proj} exhibit dissipative derivative terms, but also terms whose sign is not fixed. The homogeneous trajectories give a direct test of the curvature-square functional. Let $V_0$ denote the conserved volume. Along \eqref{berger-scale},
\begin{equation}\label{berger-energy}
 \mathcal E(g(t))=\frac{32V_0}{3a_*^2}x^{2/3}(1-x)^2.
\end{equation}
Differentiating in $x$ and applying the scalar equation yields the exact evolution law
\begin{equation}\label{berger-energy-prime}
 \frac{d}{dt}\mathcal E(g(t))=
 \frac{512V_0}{9a_*^3}x(1-x)^2(1-4x).
\end{equation}
\begin{corollary}\label{cor:nonmonotone}
 The functional $\mathcal E(g)=\int_M|\Ric_g^0|^2\ddv$ is not nonincreasing along all solutions of \eqref{HTRF}, even among homogeneous metrics of positive Ricci curvature. The same holds for $\Vol_g^{1/3}\mathcal E(g)$ and for $\mathcal L(g)=\mathcal E(g)+\tfrac12\mathcal F(g)$.
\end{corollary}
\begin{proof}
 Choose $0<x(0)<1/4$. Formula \eqref{berger-ric} gives positive Ricci curvature, which persists on this trajectory since $x(t)$ increases to $1$. Formula \eqref{berger-energy-prime} gives a strictly positive derivative until $x(t)$ reaches $1/4$ at finite time; thereafter the energy decreases strictly toward zero. The volume is constant and $\mathcal F=0$ identically, giving the other two assertions.
\end{proof}
On these metrics the total scalar curvature behaves differently. Equations \eqref{berger-ric} and \eqref{berger-scale} give
\[
 S(g(t))=\frac{V_0}{a_*}(8-2x)x^{1/3},\qquad
 \frac{dS}{dt}=\frac{64V_0}{3a_*^2}x^{2/3}(1-x)^2=2\mathcal E(g(t)),
\]
in agreement with \eqref{Sprime} at constant scalar curvature. The defect identity \eqref{defect-speed} also implies that $\mathcal N^2$ and the squared flow velocity need not decrease monotonically. Thus the counterexample distinguishes the projected equation from a negative gradient flow of the curvature-square energy, even where the elliptic correction itself vanishes. It does not contradict the convergence of these trajectories.

There is also a useful distinction between the energy and the scale-invariant pinching ratio. As $x\downarrow0$ with $V_0$ fixed, the energy in \eqref{berger-energy} tends to zero, while $a\to\infty$ and $b\to0$. Small absolute curvature-square energy at fixed volume therefore need not imply closeness to the round metric in a strong tensor topology. In this example the ratio $|\Ric^0|^2/s^2$ tends to $1/6$, which is outside the pinched interval. This explains why the existence threshold and the local stability assumptions are genuinely different kinds of conditions.

\subsection{Relation to fourth-order conformal evolutions}\label{subsec:chang}
The conformal formula for the traceless Ricci curvature gives a direct link between the curvature energy and the order of its conformal gradient equation. For $g_u=e^{2u}g$ in dimension three,
\begin{equation}\label{conf-tf}
 \Ric_{g_u}^0=\Ric_g^0-(\nabla_g^2u-du\otimes du)^0,
\end{equation}
where the trace-free part on the right is taken with respect to $g$ (it agrees with the trace-free operation on covariant $2$-tensors for $g_u$). Since $dv_{g_u}=e^{3u}dv_g$ and $|k|_{g_u}^2=e^{-4u}|k|_g^2$, it follows that
\begin{equation}\label{conf-energy}
 \mathcal E(g_u)=\int_M e^{-u}|\Ric_g^0-(\nabla_g^2u-du\otimes du)^0|_g^2\ddv.
\end{equation}
At an Einstein metric, differentiation twice at $u=t\varphi$ gives
\begin{equation}\label{conf-hessian}
 \left.\frac{d^2}{dt^2}\mathcal E(e^{2t\varphi}g)\right|_{t=0}
 =2\int_M| (\nabla_g^2\varphi)^0|^2\ddv.
\end{equation}
The same Hessian holds for the fixed-volume conformal path with initial tangent $2\varphi g$ when $\int_M\varphi\ddv=0$, because the first variation vanishes at the Einstein metric. The principal part of its scalar Euler--Lagrange operator is fourth order. In contrast, the scalar principal mode of the DeTurck-modified projected equation is $-|\xi|^2/9$ (Section~\ref{sec:local}).

Chang \cite{Chang} studies the volume-normalized conformal gradient evolution associated with the scale-invariant functional $\Vol_g^{1/3}\mathcal E(g)$. In the present sign convention the equation in a fixed conformal class is
\begin{equation}\label{chang-flow}
 \partial_tg=2\left(\Delta s_g+3|\Ric_g^0|^2-
      \frac{3}{\Vol_g}\int_M|\Ric_g^0|^2\ddv\right)g.
\end{equation}
This equation preserves volume. To see the gradient sign, set $\rho=|\Ric_g^0|^2$ and $\bar\rho=\mathcal E(g)/\Vol_g$. Directly from the conformal first variation in the proof of Proposition~\ref{EvolE}, for a variation $vg$ with $\int_M v\ddv=0$ one has
\[
 D\mathcal E_g(vg)=-\frac16\int_M v\big(\Delta s_g+3\rho-3\bar\rho\big)\ddv.
\]
Along \eqref{chang-flow}, this gives the exact dissipation
\begin{equation}\label{chang-dissipation}
 \frac{d}{dt}\mathcal E(g)=-\frac13\int_M
       (\Delta s_g+3\rho-3\bar\rho)^2\ddv\leq0.
\end{equation}
It contrasts with \eqref{berger-energy-prime}. The conformal restriction in Chang's theory and the harmonic differential restriction in \eqref{HTRF} lead to different variational and analytical mechanisms.

For the convergence statement we retain the precise hypotheses of \cite{Chang}: Theorem~1.1 gives global existence under a background-dependent small initial energy assumption for an arbitrary background metric, whereas Theorem~1.2 gives smooth convergence under the small-energy assumption with an Einstein background metric in the conformal class and the prescribed volume normalization. Consequently, in the latter setting the limiting metric is stationary for \eqref{HTRF} and is harmonically critical for $S$. If the initial metric also has constant scalar curvature, \eqref{defect-speed} identifies the small initial energy in Chang's hypothesis with the initial variational defect and one quarter of the squared prescribed velocity of \eqref{HTRF}. Local conformal flatness alone is not used as a substitute for the Einstein-background hypothesis. These statements relate the two evolutions through their variational data and equilibrium geometry; they do not transfer the fourth-order convergence theorem to the second-order projected equation.

\subsection{Concluding observations}
The exact coincidence criterion of Theorem~\ref{different} identifies the constant-scalar-curvature regime in which the two velocities agree, and Corollary~\ref{homogeneous-coincidence} explains why the homogeneous trajectories are common to both flows. The variational identity \eqref{defect-general}, the existence criterion \eqref{pinch-velocity}, and the global homogeneous dynamics \eqref{berger-scale} complement the spectral and nonlinear stability theory of Section~\ref{sec:stability}. Together they describe three distinct aspects of the projected equation: a quantitative measure of failure of harmonic criticality, existence of stationary geometry under an explicit integral curvature condition, and actual evolution to that geometry in a class of metrics with no smallness restriction. The example \eqref{berger-energy-prime} demonstrates the need for energy estimates adapted to the projection rather than an unconditional curvature-square Lyapunov principle. In the nonhomogeneous rank-changing regime the uniform low-norm cancellation of Theorem~\ref{remainder} supplies a starting point for further analysis of the original flow.

\section*{Declarations}
\paragraph{Data availability.} No datasets were generated or analyzed in this mathematical study.

\bigskip\noindent\textbf{Sergey E. Stepanov}\\
Department of Mathematics, All-Russian Institute for Scientific and Technical Information, Russian Academy of Sciences, Moscow, Russia\\
Department of Mathematics and Data Analysis, Financial University under the Government of the Russian Federation, Moscow, Russia\\
\texttt{s.e.stepanov@mail.ru}

\medskip\noindent\textbf{Irina I. Tsyganok}\\
Department of Mathematics and Data Analysis, Financial University under the Government of the Russian Federation, Moscow, Russia\\
\texttt{i.i.tsyganok@mail.ru}
\end{document}